\documentclass[12pt]{amsart}
\pdfoutput=1
\usepackage[foot]{amsaddr}

\usepackage[utf8]{inputenc}
\usepackage{indentfirst}
\usepackage{amsmath}
\usepackage{amsthm}
\usepackage{amssymb}
\usepackage{amsfonts}
\usepackage{microtype}
\usepackage{fancyhdr}
\usepackage{tikz-cd}
\usetikzlibrary{arrows}
\usetikzlibrary{positioning}
\usepackage{xcolor}
\usepackage[colorlinks]{hyperref}
\usepackage{mathtools}
\usepackage{thmtools}

\usepackage{import}
\usepackage{xifthen}
\usepackage{pdfpages}
\usepackage{transparent}

\usepackage[
  margin=1in,
  includefoot,
  footskip=30pt,
]{geometry}

\usepackage{csquotes}

\usepackage[style=alphabetic, citestyle=alphabetic]{biblatex}
\hypersetup{
  colorlinks = true,
  citecolor = {purple!70!black},
  linkcolor = {red!60!black}
}

\newcommand{\A}{\mathbb{A}}
\newcommand{\CC}{\mathbb{C}}

\newcommand{\OO}{\mathcal{O}}
\newcommand{\PP}{\mathbb{P}}
\newcommand{\QQ}{\mathbb{Q}}

\newcommand{\ZZ}{\mathbb{Z}}

\newcommand{\Ext}{\mathrm{Ext}}

\newcommand{\Hom}{\mathrm{Hom}}

\newcommand{\RHom}{\mathrm{RHom}}

\newcommand{\Coh}{\mathrm{Coh}}
\newcommand{\Dbcoh}{D^b_{\!\mathrm{coh}}}

\newcommand{\cA}{\mathcal{A}}
\newcommand{\cB}{\mathcal{B}}

\newcommand{\emptyperp}{{}^\perp}
\newcommand{\infinity}{\infty}

\newcommand{\id}{\mathrm{id}}
\newcommand{\rdim}{\operatorname{rdim}}
\newcommand{\add}{\operatorname{add}}
\newcommand{\cH}{\mathcal{H}}
\newcommand{\Cone}{\operatorname{Cone}}
\newcommand{\Bl}{\operatorname{Bl}}

\newcommand{\dual}{{\scriptstyle\vee}}
\newcommand{\iso}{\simeq}
\newcommand{\caniso}{\cong}
\newcommand{\isoarrow}{\xrightarrow{\sim}}
\newcommand{\monoarrow}{\hookrightarrow}
\newcommand{\epiarrow}{\twoheadrightarrow}

\newcommand{\im}{\operatorname{im}\,}
\newcommand{\rk}{\operatorname{rk}}

\newcommand{\supp}{\operatorname{supp}}

\newcommand{\Gr}{\operatorname{Gr}}

\declaretheoremstyle[
headformat=\NUMBER.\,\NAME\NOTE,
postheadspace=.5em,
spaceabove=6pt,
headfont=\normalfont\small\scshape,
notefont=\normalfont\small\mdseries, notebraces={(}{)},
bodyfont=\normalfont\itshape
]{plainswap}
\declaretheoremstyle[
headformat=\NAME\NOTE,
postheadspace=.5em,
spaceabove=6pt,
headfont=\normalfont\small\scshape,
notefont=\normalfont\small\mdseries, notebraces={(}{)},
bodyfont=\normalfont\itshape
]{nonumplainswap}
\declaretheoremstyle[
headformat=\NUMBER.\,\NAME\NOTE,
postheadspace=.5em,
spaceabove=6pt,
headfont=\normalfont\small\scshape,
notefont=\normalfont\mdseries, notebraces={(}{)},
bodyfont=\normalfont
]{definitionswap}
\declaretheoremstyle[
headformat=\NAME\NOTE,
postheadspace=.5em,
spaceabove=6pt,
headfont=\normalfont\itshape,
notefont=\mdseries, notebraces={(}{)},
bodyfont=\normalfont
]{myremark}

\declaretheorem[style=plainswap, name=Theorem, sharenumber=subsection]{theorem}

\declaretheorem[style=plainswap, numberlike=theorem, name=Proposition]{proposition}

\declaretheorem[style=plainswap, numberlike=theorem, name=Lemma]{lemma}
\declaretheorem[style=plainswap, numberlike=theorem, name=Corollary]{corollary}

\theoremstyle{definition}
\declaretheorem[style=definitionswap, numberlike=theorem, name=Definition]{definition}

\declaretheorem[style=definitionswap, numberlike=theorem, name=Remark]{remark}

\theoremstyle{remark}

\numberwithin{equation}{theorem}

\usepackage{quiver}

\title{Rouquier dimension of gluings of curve-like categories}

\author[Ya.~Khromenkov]{Yaroslav Khromenkov$^{1}$}
\address{$^1$Independent Researcher, California, USA}
\email{yaroslavkhromenkov@gmail.com}

\author[D.~Pirozhkov]{Dmitrii Pirozhkov$^{2}$}
\address{$^2$Steklov Mathematical Institute of Russian Academy of Sciences, Moscow, Russia}
\email{dpirozhkov@mi-ras.ru}

\begin{document}


\maketitle

\begin{abstract}
Orlov conjectured in 2009 that for any smooth projective variety $X$ the Rouquier dimension of the bounded derived category of coherent sheaves $\Dbcoh(X)$ is equal to the dimension of $X$, and proved this conjecture in the case of curves. Using his techniques and their more recent developments, we show that many ruled surfaces, including product surfaces $C \times \PP^1$ and all rational surfaces, have Rouquier dimension two and thus satisfy Orlov's conjecture. These surfaces, as well as some higher-dimensional examples, are handled by a construction of fast classical generators for some triangulated categories admitting semi-orthogonal decompositions where all components are derived categories of curves.
\end{abstract}

\section{Introduction}

For a triangulated category $T$ its \textit{Rouquier dimension} is an integer defined as the generating time of the fastest strong generator if it exists, or infinity otherwise. In the paper~\cite{rouquier-dimension} introducing this invariant, Rouquier proved that for any smooth projective variety $X$ there is an inequality
\[ \dim X \leq \rdim \Dbcoh(X) \leq 2 \dim X, \]
where $\rdim$ denotes Rouquier dimension and $\Dbcoh(X)$ is the bounded derived category of coherent sheaves on $X$. Orlov conjectured~\cite{orlov-curves} that in fact we always have $\rdim \Dbcoh(X)$ equal to $\dim X$. So far the conjecture is still open, with the existing supporting results roughly fitting into one of four classes:
\begin{itemize}
\item varieties admitting a sufficiently nice resolution of the diagonal $\Delta_X \subset X \times X$: projective spaces, Grassmannians, del Pezzo surfaces~\cite{ballard-favero}, some Fano threefolds, normal toric varieties~(\cite{favero-huang-toric}, \cite{hanlon-hicks-lazarev-toric}). Note that many varieties, such as products of two curves of positive genus, cannot be handled by this method~\cite{olander-diagonal-dimension}.
\item various ADE-tricks: the derived category of an ADE-type quiver has Rouquier dimension zero, even though it has a more interesting internal structure than the category of vector spaces. This observation is crucial for proving Orlov's conjecture for a product of a Fermat K3 surface with two Fermat elliptic curves~\cite{ballard-favero-katzarkov} or for a blow-up of the projective plane in up to nine distinct points~\cite{pirozhkov-blowups}.
\item one-dimensional geometric objects: smooth projective curves have Rouquier dimension one~\cite{orlov-curves}, later generalized to some orbifold curves in~\cite{elagin-calculating-dimensions} and to all orbifold curves in~\cite{bhaduri-goldberg-robotis-dimension-curves}.
\item a variant of Orlov's conjecture allowing a countable sequence of strong generators is proved in~\cite{olander-generation-time}.
\end{itemize}
This is not an exhaustive list of results concerning Orlov's conjecture, but the classification more or less stands. In this paper we extend the methods used in the third class of results to handle some higher-dimensional geometric objects, specifically the ones whose derived categories are semi-orthogonally glued from derived categories of curves.

Orlov proved in~\cite{orlov-curves} that for any smooth projective curve~$C$ the Rouquier dimension of~$\Dbcoh(C)$ is equal to one. The same argument could be applied to other triangulated categories: what Orlov uses is that~$\Coh(C)$ is a hereditary abelian category which admits a \textit{slope function}~$\mu\colon \Coh(C) \to \QQ \cup \{\infinity\}$ satisfying a few conditions parallel to some well-known facts about semistable sheaves on curves. For example, the paper~\cite{bhaduri-goldberg-robotis-dimension-curves}, relying upon the results of the PhD thesis~\cite{taams-sheaves-stacky}, establishes enough properties of slope-stable sheaves on smooth projective orbifold curves to adapt Orlov's argument and show that orbifold curves also have Rouquier dimension one. The specific method for constructing strong generators with generating time one used in these papers does not select a single canonical generator, but provides many choices.

In this paper we consider triangulated categories which admit semi-orthogonal decompositions whose components are all equivalent to bounded derived categories of coherent sheaves on (potentially orbifold) curves, with some extra conditions on the gluing data. In order to make precise the class of categories we work with, let us introduce some definitions. The first definition is a standard one.

\begin{definition}
  \label{def:slope_function}
  Let~$\cA$ be an abelian category. A function~$\mu\colon \cA \backslash \{0\} \to \QQ \cup \{\infinity\}$ on the set of isomorphism classes of nonzero objects in~$\cA$ is called a \textit{slope function} for~$\cA$ if for each pair of~$\mu$-semistable objects~$A_1, A_2$ with~$\mu(A_1) < \mu(A_2)$ we have~$\Hom_{\cA}(A_2, A_1) = 0$ and each nonzero object~$A \in \cA$ admits a finite Harder--Narasimhan filtration with respect to~$\mu$.
\end{definition}

We say that an abelian category~$\cA$ equipped with a slope function~$\mu\colon \cA \backslash \{0\} \to \QQ \cup \{\infinity\}$ is a \textit{curve-like (abelian) category} if, roughly speaking, Orlov's argument from~\cite{orlov-curves} works in~$(\cA, \mu)$. A precise definition is given in Definition~\ref{def:curve_like_category} in Section~\ref{sec:curvelike_categories}. If~$C$ is a smooth projective (orbifold) curve, the category of coherent sheaves on~$C$ with the usual slope function is an example of a curve-like category. The point of introducing the notion of a curve-like category is not the extra generality it affords, but rather to simplify the notation and abstract away the irrelevant geometry in many of the key proofs.

For the next definition note that if $\mu\colon \cA \backslash \{0\} \to \QQ \cup \{ \infinity \}$ is a slope function, for any nonzero object $A \in \cA$ we denote by $\mu_{-}(A)$ and $\mu_{+}(A)$ the minimal and the maximal slopes in the Harder--Narasimhan filtration of $A$, and for the zero object we define $\mu_{-}(0) = +\infinity$ and $\mu_{+}(0) = -\infinity$ following the standard convention about a minimum and a maximum over an empty set.

\begin{definition}
  \label{def:slope_compatible_functor}
  Let~$(\cA, \mu)$ and~$(\cA^\prime, \mu^\prime)$ be two abelian categories equipped with slope functions. A functor~$\Phi\colon \cA \to \cA^\prime$ is called \textit{slope-compatible} if it satisfies three conditions:
  \begin{itemize}
  \item~$\Phi$ is an exact functor;
  \item for any sequence of objects~$A_1, A_2, \ldots \in \cA$ such that~$\mu_{-}(A_i) \to +\infinity$ the images under~$\Phi$ satisfy~$\mu^\prime_{-}(\Phi(A_i)) \to +\infinity$.
  \item for any sequence of objects~$A_1, A_2, \ldots \in \cA$ such that~$\mu_{+}(A_i) \to -\infinity$ the images under~$\Phi$ satisfy~$\mu^\prime_{+}(\Phi(A_i)) \to -\infinity$.
  \end{itemize}
\end{definition}

The basic example of a slope-compatible functor to keep in mind is an endofunctor
\[
  \Coh(C) \xrightarrow{- \otimes E} \Coh(C)
\]
for a curve~$C$ given by the tensor multiplication by some vector bundle~$E$. It is exact and it is easy to check that it is slope-compatible (it only changes the values of~$\mu_{-}$ and~$\mu_{+}$ by adding or subtracting a constant). The zero functor is also considered slope-compatible.

In fact, if both categories from Definition~\ref{def:slope_compatible_functor} are equivalent to the categories of coherent sheaves on smooth projective curves with a standard slope function, then any exact functor automatically satisfies the two slope-limit conditions, so any exact functor is slope-compatible. We prove this in Proposition~\ref{prop:all_exact_are_slope_compatible}.

Now we can state the main theorem.

\begin{theorem}[{Theorem~\ref{impl:main_theorem}}]
  \label{thm:main_theorem}
  Let~$T$ be a triangulated category which admits a semi-orthogonal decomposition
  \[ T = \langle D^{b}(\cA_1), D^{b}(\cA_2), \ldots, D^{b}(\cA_n) \rangle \]
  where each~$\cA_i$ admits a slope function~$\mu_i$ such that the pair~$(\cA_i, \mu_i)$ is a curve-like abelian category. Assume, moreover, that for each~$i < n$ the adjacent gluing functor of the semi-orthogonal decomposition
  \[ B_{i, i+1}\colon D^{b}(\cA_{i+1}) \to D^{b}(\cA_{i}) \]
  is the derived functor of some slope-compatible (exact) functor~$\Phi_{i, i+1}\colon \cA_{i+1} \to \cA_{i}$ between~$(\cA_{i+1}, \mu_{i+1})$ and~$(\cA_i, \mu_i)$. Then the Rouquier dimension of~$T$ is at most~$n$.
\end{theorem}

Recall that the gluing functor $B_{i, i+1}\colon D^{b}(\cA_{i+1}) \to D^{b}(\cA_{i})$ is defined by the fact that for all $M \in D^{b}(\cA_{i}), M^\prime \in D^{b}(\cA_{i+1})$ there is a canonical isomorphism
\[ \Hom_{T}(M, M^\prime) \caniso \Hom_{D^{b}(\cA_{i})}(M, B_{i, i+1}(M^\prime)). \]
For sufficiently nice categories $T$ the gluing functors automatically exist since all components of the semi-orthogonal decomposition are saturated categories~\cite{bondal-vdbergh}.

The proof of Theorem~\ref{thm:main_theorem} is somewhat tricky. It starts, naturally, by choosing strong generators~$\{ G_i \in D^{b}(\cA_{i}) \}_{i = 1, \ldots, n}$ of generating time one in each component of the semi-orthogonal decomposition of~$T$ by adapting Orlov's construction~(\cite{orlov-curves}) to arbitrary curve-like categories. Using the generators~$\{ G_i \}$ and the projection triangles associated to the semi-orthogonal decomposition we see that any object of~$T$ is a direct summand of an object which admits a filtration with~$2n$ nonzero components such that the associated graded factors lie in the subset~$\add(\oplus G_i) \subset T$~(i.e., can be obtained from $G_1, \ldots, G_n$ using shifts, finite direct sums, and passing to direct summands). If the generators~$\{ G_i \}$ of the components were chosen arbitrarily, independent of each other, then this filtration leads to a weak upper bound~$\rdim T \leq 2 n - 1$, and this is the best we can do.

However, Orlov's construction does not produce a single canonical generator, there are multiple auxiliary choices made along the way. For example, the argument as written in the original paper~\cite{orlov-curves} depends on a choice of a line bundle $\mathcal{L}$ on a smooth projective curve $C$ (of positive genus) with the only condition being that the degree of $\mathcal{L}$ is at least $8 g(C)$, but it is easy to see that there is even more freedom available. We axiomatize the flexibility we need in Definition~\ref{def:uniform_presentation_property}, which is part of the definition of curve-like categories. It turns out that if we carefully select the constants used by Orlov's construction for each component $D^{b}(\cA_{i})$ so that the choices for different components are compatible with each other in a certain way (using the slope-compatibility assumption of Theorem~\ref{thm:main_theorem}), then the filtration with $2 n$ nonzero components constructed above partially degenerates: almost half of the consecutive gluing maps in the filtration become independent of each other (see Definition~\ref{def:tower_split}). By that we mean that passing to the coarser filtration where we omit $n - 1$ of the $2 n$ filtration steps still results in a filtration whose associated graded factors lie in the subset $\add(\oplus G_i)$, thus showing that $2 n - (n - 1) - 1 = n$ cones suffice to get an arbitrary object of $T$ using the direct sum $\oplus G_i$ as a classical generator, and this finishes the proof of the theorem.

The key technical fact ensuring the degeneration of the filtration is proved in Lemma~\ref{lem:key_lemma}, but the conceptual substance of that degeneration is quite puzzling to the authors of this paper, it still feels like a miracle. It means that the obstructions, being certain $\Ext^1$-classes in $T$ which depend on many auxiliary choices, are zero. The freedom we have in choosing the generators does not allow us to prove that the whole obstruction space is zero; in fact, the opposite is the case: our freedom only lets us enlarge the space containing the obstruction elements even further. Nevertheless, when the generators are chosen accordingly, each specific obstruction map in $T$ can be proved to be zero ultimately due to the specific internal details of Orlov's construction.

Let us mention some applications of the main theorem. The most direct one concerns projectivizations of vector bundles over curves. It works in the same way both for the ``usual'' curves (which are schemes) and for orbifold curves (which are stacks). For the terminology and the concepts related to orbifold curves see Definition~\ref{def:orbifold_curve} and Section~\ref{sec:orbifold_mckay}.

\begin{corollary}[{see Corollary~\ref{impl:projectivizations_satisfy_orlov} and Lemma~\ref{impl:orbifold_projectivizations_satisfy_orlov}}]
  \label{cor:projectivizations_satisfy_orlov}
  Let~$C$ be a smooth projective curve or a tame smooth projective orbifold curve, let~$E$ be a vector bundle on~$C$, and let~$\pi\colon \PP_{C}(E) \to C$ be the relative projectivization morphism. Then~$\PP_{C}(E)$ satisfies Orlov's conjecture, i.e., we have~$\rdim \Dbcoh(\PP_{C}(E)) = \dim \PP_{C}(E)$.
\end{corollary}

\begin{remark}
  The result is novel even when the bundle $E$ is trivial. If~$C$ is a smooth projective curve of positive genus, the fact that~$\rdim(C \times \PP^1)$ is equal to 2 was not known before. To illustrate the difficulty, note that if we start with a semi-orthogonal decomposition
  \[ \Dbcoh(C \times \PP^1) = \langle \Dbcoh(C) \boxtimes \OO_{\PP^1}, \Dbcoh(C) \boxtimes \OO_{\PP^1}(1) \rangle \]
  and pick a classical generator~$G \in \Dbcoh(C)$ with generating time one, then the direct sum
  \[ (G \boxtimes \OO_{\PP^1}) \oplus (G \boxtimes \OO_{\PP^1}(1)) \in \Dbcoh(C \times \PP^1) \]
  is a classical generator, but does not necessarily have generating time~$2$. To get an optimally fast generator for~$\Dbcoh(C \times \PP^1)$, we choose two different (but somehow compatible) generators for the two copies of~$\Dbcoh(C)$ appearing as the semi-orthogonal components in the decomposition of~$\Dbcoh(C \times \PP^1)$, showing that the cumbersome process of choosing constants compatibly in the proof of Theorem~\ref{thm:main_theorem} is not a pointless procedure.
\end{remark}

The idea of the argument is that by Orlov's theorem on projectivizations \cite{orlov-blowups} there exists a semi-orthogonal decomposition of $\Dbcoh(\PP_{C}(E))$ into several copies of $\Dbcoh(C)$, such that each adjacent gluing functor $\Dbcoh(C) \to \Dbcoh(C)$ is given by the tensor multiplication with the vector bundle $E^\dual$. As such, all adjacent gluing functors are slope-compatible and Theorem~\ref{thm:main_theorem} provides an upper bound on Rouquier dimension.

We also have a slight generalization of Theorem~\ref{impl:main_theorem} (Proposition~\ref{prop:blockified_main_theorem}) where a linear sequence of curve-like categories is replaced by a sequence of blocks of pairwise orthogonal curve-like categories, allowing us to generalize Corollary~\ref{cor:projectivizations_satisfy_orlov}.

\begin{corollary}[{see Corollary~\ref{impl:relative_grassmannians} and Lemma~\ref{impl:orbifold_grassmannians_satisfy_orlov}}]
  \label{cor:relative_grassmannians}
  Let $C$ be a smooth projective curve or a tame smooth projective orbifold curve, and let $E$ be a vector bundle on $C$. Let $0 < k < \rk(E)$ be an integer. Consider the relative Grassmannian $\pi\colon \Gr_{C}(k, E) \to C$. Then the Rouquier dimension of $\Dbcoh(\Gr_{C}(k, E))$ equals $\dim \Gr_{C}(k, E)$.
\end{corollary}

A more intriguing application of Theorem~\ref{thm:main_theorem} handles a particular class of iterated blow-ups of ruled surfaces by comparing them with coarse moduli spaces of certain orbifold surfaces. The special feature of this class of iterated blow-ups is that while the structure of each connected component of the exceptional divisor is severely constrained, the number of the connected components does not matter for the argument. This is somewhat unusual when compared to most other instances where Orlov's conjecture is known; for example, the tilting bundle approach as in~\cite{ballard-favero} relies on the negativity of the canonical class, while the case of toric surfaces (covered by~\cite{favero-huang-toric} and~\cite{hanlon-hicks-lazarev-toric}) allows at most 3 connected components in the exceptional divisor for the map to $\PP^2$.

\begin{theorem}[{see Theorem~\ref{impl:blowups_satisfy_orlov}}]
  \label{thm:blowups_satisfy_orlov}
  Let $X$ be a smooth projective curve, and let $E$ be a rank two vector bundle on $X$. Consider the projectivization morphism $\pi\colon \PP_{X}(E) \to X$. Let $X_s \subset X$ be a finite set of closed points, and let $\iota\colon X_s \monoarrow \PP_{X}(E)$ be the set of lifts of $X_s$ along the morphism $\pi\colon \PP_{X}(E) \to X$. Then the blow-up $S$ of $\PP_{X}(E)$ in the set $\iota(X_s) \subset \PP_{X}(E)$ satisfies Orlov's conjecture, i.e., $\rdim \Dbcoh(S) = 2$. Moreover, if $S^\prime \to S$ is a birational morphism whose composite $S^\prime \to S \to \PP_{X}(E)$ is a parabolic iterated blow-up of $\PP_{X}(E)$ (Definition~\ref{def:parabolic_iterated_blowup}) with respect to $(X_s, \iota)$, then $S^\prime$ also satisfies Orlov's conjecture.
\end{theorem}

The core of the proof of Theorem~\ref{thm:blowups_satisfy_orlov} is a theorem by Ishii and Ueda~\cite[Thm.~1.4]{ishii-ueda-mckay}, which is a version of derived McKay correspondence. That theorem shows that for certain orbifold surfaces the derived category of coherent sheaves on the orbifold surface contains, as an admissible subcategory, the derived category of the minimal resolution of the coarse moduli space of that orbifold surface. Since the Rouquier dimension of an admissible subcategory cannot be larger than the dimension of the ambient category, we finish the proof using Corollary~\ref{cor:projectivizations_satisfy_orlov}, which provides many examples of orbifold surfaces of Rouquier dimension two.

A simple geometric trick lets us deduce the following consequence. Previously, among rational surfaces, only blow-ups of $\PP^2$ in up to nine distinct points were known to have Rouquier dimension two~\cite{pirozhkov-blowups}, while Theorem~\ref{thm:blowups_satisfy_orlov} handles an arbitrary rational surface.

\begin{corollary}[{see Corollary~\ref{impl:plane_blowups_satisfy_orlov}}]
  \label{cor:plane_blowups_satisfy_orlov}
  Let $S$ be a smooth projective rational surface. Then~$S$ satisfies Orlov's conjecture, i.e., $\rdim \Dbcoh(S) = 2$.
\end{corollary}

The proof of Theorem~\ref{thm:blowups_satisfy_orlov} as presented in Section~\ref{sec:orbifold_mckay} is a tight chain of results about orbifold curves and surfaces cited from existing literature. This streamlined argument feels a bit magical, so to unveil the idea behind it we indicate a more direct approach towards proving a basic case of Theorem~\ref{thm:blowups_satisfy_orlov}. Let $\pi\colon S \to \PP^1 \times \PP^1$ be a map which is a blow-up of several distinct points $Z \subset \PP^1 \times \PP^1$. Then by Orlov's blow-up decomposition~\cite{orlov-blowups} we have a SOD
  \begin{equation}
    \label{eq:blowup_exposition_first_sod}
    \Dbcoh(S) = \langle \Dbcoh(\PP^1) \otimes \OO(-H), \Dbcoh(\PP^1), \OO_{E_1}, \ldots, \OO_{E_m} \rangle,
  \end{equation}
where $E_1, \ldots, E_m$ are exceptional divisors of the map $\pi$ and $\OO(-H)$ is the relative tautological bundle for the projection $\PP^1 \times \PP^1 \to \PP^1$ to the second component. Consider the orthogonal complement to the first component of the semi-orthogonal decomposition~(\ref{eq:blowup_exposition_first_sod}):
\[ \cA := \emptyperp (\Dbcoh(\PP^1)(-H)) = \langle \Dbcoh(\PP^1), \OO_{E_1}, \ldots, \OO_{E_m} \rangle \subset \Dbcoh(S). \]
By construction the category $\cA$ is the result of gluing several pairwise orthogonal exceptional objects to the category $\Dbcoh(\PP^1)$.

There are other triangulated categories with the same kind of a semi-orthogonal decomposition: for instance, if~$\mathcal{X}$ is an orbifold curve whose coarse moduli space is isomorphic to~$\PP^1$ and all stabilizer groups of stacky points in~$\mathcal{X}$ are isomorphic to~$\ZZ / 2 \ZZ$, then the derived category of coherent sheaves on~$\mathcal{X}$ can also be identified with a gluing of several pairwise orthogonal exceptional objects to the category~$\Dbcoh(\PP^1)$~(see, e.g.,~\cite[Th.~1.6]{ishii-ueda-mckay}). Moreover, if the blow-up center~$Z \subset \PP^1 \times \PP^1$ satisfies the condition that for any point~$p \in \PP^1$ the fiber~$\PP^1 \times \{ p \}$ contains at most one point from~$Z$, then the gluing data for the semi-orthogonal decompositions of~$\cA$ and of~$\Dbcoh(\mathcal{X})$ can be matched up, leading to an equivalence of categories~$F\colon \cA \isoarrow \Dbcoh(\mathcal{X})$ (where~$\mathcal{X}$ is the root stack of~$\PP^1$ of order two along the image of~$Z \subset \PP^1 \times \PP^1$ under the projection to the second coordinate). Using the equivalence~$F$ we can rewrite the semi-orthogonal decomposition~(\ref{eq:blowup_exposition_first_sod}):
  \begin{equation}
    \label{eq:blowup_exposition_second_sod}
    \Dbcoh(S) = \langle \Dbcoh(\PP^1) \otimes \OO(-H), \Dbcoh(\mathcal{X}) \rangle.
  \end{equation}

Now the desired equality~$\rdim \Dbcoh(S) = 2$ would follow from Theorem~\ref{thm:main_theorem} if we knew that the gluing functor for the semi-orthogonal decomposition~(\ref{eq:blowup_exposition_second_sod}) is slope-compatible. Since the gluing data of the original semi-orthogonal decomposition~(\ref{eq:blowup_exposition_first_sod}) for~$\Dbcoh(S)$ is very simple and concrete, it is possible to track it through the equivalence~$F\colon \cA \isoarrow \Dbcoh(\mathcal{X})$ and prove by a direct computation that the gluing functor of~(\ref{eq:blowup_exposition_second_sod}) is slope-compatible. Or rather, it is not hard to \textit{guess} a slope-compatible functor $\Dbcoh(\mathcal{X}) \to \Dbcoh(\PP^1)$ that we should get as the answer, but rigorously proving that the guessed functor is isomorphic to the actual gluing functor is a bit technical. The required computations naturally identify the category $\Dbcoh(S)$ with an admissible subcategory of the derived category of an orbifold surface constructed as a projectivization of a rank two vector bundle on $\mathcal{X}$. Such identifications have been studied previously, so by citing the relevant results~(\cite{ishii-ueda-mckay}, \cite{rollin-singer-parabolic}) we can avoid any explicit computations and get stronger results for free. This is exactly what we chose to do in Section~\ref{sec:orbifold_mckay}.

\textbf{Structure of the paper}. In Section~\ref{sec:preliminaries} we briefly recall the notion of Rouquier dimension and its basic properties. In Section~\ref{sec:curvelike_categories} we define curve-like abelian categories and check that the categories of coherent sheaves on (possibly orbifold) curves are curve-like in that sense. In Section~\ref{sec:orlov_construction} we apply Orlov's construction from~\cite{orlov-curves} to any curve-like category and identify conditions under which Orlov-style generators in two different curve-like categories are in a certain sense compatible with an exact functor between the two categories (Lemma~\ref{lem:key_lemma}). Section~\ref{sec:idea_of_the_proof} is mostly expository, in it we explain and motivate the structure of the proof of Theorem~\ref{thm:main_theorem} by looking at a trivial example. In Section~\ref{sec:main_proof} we prove Theorem~\ref{thm:main_theorem}. In Section~\ref{sec:orbifold_mckay} we compare certain blow-ups of ruled surfaces with projectivizations of vector bundles on orbifold curves, and deduce Theorem~\ref{thm:blowups_satisfy_orlov} and Corollary~\ref{cor:plane_blowups_satisfy_orlov}. Finally, in Section~\ref{sec:exact_are_slope_compatible} we show, in Proposition~\ref{prop:all_exact_are_slope_compatible}, that in a geometric setting any exact functor is in fact slope-compatible.

\textbf{AI disclosure}. All novel mathematical ideas and the key proofs are fully due to AI (Claude Fable 5). All definitions (most notably Definition~\ref{def:slope_compatible_functor}), the overall structure of the argument, and every word in this paper are by human authors. The original AI-written artifact was a direct proof of Corollary~\ref{cor:projectivizations_satisfy_orlov} and the basic case of Theorem~\ref{thm:blowups_satisfy_orlov}, but the abstractions used in the AI's argument were confusing and irrelevant, with no clean statements like the one of Theorem~\ref{thm:main_theorem}. The authors have rewritten, simplified, and strengthened the results obtained by AI.

\textbf{Acknowledgments}. Yaroslav Khromenkov would like to thank Mihnea Popa for introducing him to Orlov's conjecture and for many valuable conversations. Dmitrii Pirozhkov thanks Alexander Kuznetsov and Alexander Efimov for thought-provoking questions and interesting discussions.

\textbf{Conventions}. We work over an algebraically closed field of characteristic zero that we call $\CC$. All abelian and triangulated categories, all functors, and all algebraic varieties are assumed to be over the field $\CC$. For an abelian category $\cA$ we use $D^{b}(\cA)$ to refer to its bounded derived category. For an algebraic variety (or a stack) $X$ we often use a shorthand notation $D(X)$ to refer to $\Dbcoh(X)$, the bounded derived category of coherent sheaves on $X$.

\section{Preliminaries}
\label{sec:preliminaries}

In this section we briefly recall a few well-known definitions, mostly to fix the choice of notation, and recall some basic properties of them. We omit the proofs, they can be found in the foundational papers~\cite{bondal-vdbergh} and~\cite{rouquier-dimension}.

\begin{definition}
  \label{def:notation_add}
  Let $T$ be a triangulated category, and let $G \in T$ be an object. The subset $\add(G) \subset T$ is the smallest subset of $T$ which contains $G$ and is closed under isomorphisms, shifts, finite direct sums, and passing to direct summands.
\end{definition}

\begin{definition}
  \label{def:rouquier_dimension}
  Let $T$ be a triangulated category. For an object $G \in T$ we inductively define subsets of objects $\langle G \rangle_{n} \subset T$ for all $n \geq 1$ as follows: $\langle G \rangle_1 := \add(G)$, and, for each $n \geq 1$, assuming that $\langle G \rangle_n$ is already defined, we say that an object $E \in T$ belongs to $\langle G \rangle_{n+1}$ if and only if there exists a distinguished triangle
    \[ E_1 \to E \oplus E^\prime \to E_n \to E_1 [1] \]
  in the category $T$ such that $E_1 \in \langle G \rangle_1$, $E_n \in \langle G \rangle_n$, and $E^\prime \in T$ is an arbitrary object. This notation lets us give several definitions:
  \begin{itemize}
  \item An object $G \in T$ is a \textit{strong generator} if for some $n \in \ZZ_{\geq 0}$ we have $\langle G \rangle_{n+1} = T$.
  \item The \textit{generating time} of a strong generator $G \in T$ is the smallest $n \in \ZZ_{\geq 0}$ such that $\langle G \rangle_{n+1} = T$.
  \item The \textit{Rouquier dimension} $\rdim(T)$ of $T$ is the smallest $n \in \ZZ_{\geq 0}$ such that there exists a strong generator $G \in T$ with generating time $n$, or $\infinity$ if $T$ has no strong generators.
  \end{itemize}
\end{definition}

\begin{lemma}
  \label{lem:rouquier_geometric_bounds}
  Let $X$ be a smooth projective variety. Then we have an inequality
  \[ \dim X \leq \rdim \Dbcoh(X) \leq 2 \dim X, \]
  where $\Dbcoh(X)$ is the bounded derived category of coherent sheaves on $X$.
\end{lemma}

\begin{definition}
  \label{def:admissible_subcategory}
  Let $T$ be a triangulated category. A strictly full triangulated subcategory $\cA \subset T$ is \textit{admissible} if the inclusion functor $\cA \monoarrow T$ admits both a left adjoint and a right adjoint functors.
\end{definition}

\begin{lemma}
  \label{lem:rouquier_of_admissible_bound}
  Let $T$ be a triangulated category, and let $\cA \subset T$ be an admissible subcategory. Then $\rdim \cA \leq \rdim T$.
\end{lemma}

\begin{definition}
  \label{def:sod}
  Let $T$ be a triangulated category. A \textit{semi-orthogonal decomposition} of $T$ is a pair $\langle \cA, \cB \rangle$ of admissible subcategories such that:
  \begin{itemize}
  \item for any $A \in \cA, B \in \cB$ we have $\Hom_{T}(B, A) = 0$;
  \item the smallest strictly full triangulated subcategory of $T$ containing both $\cA$ and $\cB$ is equal to $T$.
  \end{itemize}
\end{definition}

\begin{lemma}
  \label{lem:rouquier_of_sod}
  Let $T$ be a triangulated category, and let $T = \langle \cA, \cB \rangle$ be a semi-orthogonal decomposition. Then $\rdim T \leq \rdim \cA + \rdim \cB + 1$.
\end{lemma}

\section{Curve-like categories}
\label{sec:curvelike_categories}

\begin{definition}
  \label{def:curve_like_category}
  Let $\cA$ be an abelian category, and let $\mu\colon \cA \backslash \{0\} \to \QQ \cup \{\infinity\}$ be a slope function. We say that the pair $(\cA, \mu)$ is \textit{curve-like} if the following conditions are satisfied:
  \begin{itemize}
  \item the category $\cA$ is hereditary (i.e., $\Ext^{\geq 2}_{\cA}(-, -) = 0$);
  \item there exists a constant $M_{\cA} \in \QQ_{> 0}$ such that for any two semistable objects $A_1, A_2 \in \cA$ satisfying a slope inequality $\mu(A_1) + M_{\cA} < \mu(A_2)$ we have $\Ext^1_{\cA}(A_1, A_2) = 0$;
  \item the pair $(\cA, \mu)$ satisfies the uniform presentation property from Definition~\ref{def:uniform_presentation_property} below.
  \end{itemize}
\end{definition}

As a harmless abuse of notation, sometimes for a curve-like category $(\cA, \mu)$ we also call the bounded derived category $D^{b}(\cA)$ curve-like.

We will need the following basic consequence of the $\Ext^1$-vanishing condition in Definition~\ref{def:curve_like_category}.

\begin{lemma}
  \label{lem:ext_vanishing_constant_non_semistable}
  Let $(\cA, \mu)$ be a curve-like abelian category, and let $M_{\cA}$ be the $\Ext^1$-vanishing constant from Definition~\ref{def:curve_like_category}. If $A_1, A_2 \in \cA$ are two objects and $\mu_{+}(A_1) + M_{\cA} < \mu_{-}(A_2)$, then $\Ext^1_{\cA}(A_1, A_2) = 0$.
\end{lemma}

\begin{proof}
  Induction on the lengths of the Harder--Narasimhan filtrations on $A_1$ and $A_2$.
\end{proof}

The uniform presentation property is the content of Orlov's key construction from the paper \cite{orlov-curves}. It says that all sufficiently positive objects in $\cA$ admit presentations in terms of sufficiently negative objects, and vice versa.

\begin{definition}
  \label{def:uniform_presentation_property}
  Let~$(\cA, \mu)$ be an abelian category with a slope function. We say that it satisfies the \textit{uniform presentation property} if for each slope threshold number~$\lambda \in \QQ$ we have the following two statements:
  \begin{itemize}
  \item~$\exists P_0, P_1 \in \cA$ a pair of objects with~$\mu_{+}(P_0)$ and~$\mu_{+}(P_1)$ finite, such that for any~$E \in \cA$ with~$\mu_{-}(E) \geq \lambda$ there exists an exact sequence
  \[ P_0^{a_0} \to P_1^{a_1} \to E \oplus E^\prime \to 0 \]
  for some object~$E^\prime \in \cA$. Moreover, for each number~$\lambda_{-} < \lambda$ we may find a pair~$P_0, P_1$ such that the maximal Harder--Narasimhan slopes~$\mu_{+}(P_0)$ and~$\mu_{+}(P_1)$ are less than~$\lambda_{-}$
  \item~$\exists Q_0, Q_1 \in \cA$ a pair of objects with~$\mu_{+}(Q_0)$ and~$\mu_{+}(Q_1)$ finite, such that for any~$E \in \cA$ with~$\mu_{+}(E) < \lambda$ there exists an exact sequence
  \[ 0 \to E \oplus E^{\prime \prime} \to Q_0^{a_0} \to Q_1^{a_1} \]
  for some object~$E^{\prime \prime} \in \cA$. Moreover, for each number~$\lambda_{+} > \lambda$ we may find a pair~$Q_0, Q_1$ such that the minimal Harder--Narasimhan slopes~$\mu_{-}(Q_0)$ and~$\mu_{-}(Q_1)$ are larger than~$\lambda_{+}$.
  \end{itemize}
\end{definition}

The uniform presentation property depends on a triple of constants $\lambda_{-} < \lambda < \lambda_{+}$ and thus forms a flexible analogue of \cite[Main Lemma~8]{orlov-curves}. However, the added flexibility is usually automatic if there is a functorial way of modifying slopes for objects in the abelian category, such as, for example, by twisting coherent sheaves on a curve by line bundles of nonzero degrees.

\begin{lemma}
  \label{lem:nonuniform_presentation_property}
  Let~$(\cA, \mu)$ be an abelian category with a slope function.
  Assume that there exists a number~$\lambda \in \QQ$ and four objects
 ~$P_0, P_1, Q_0, Q_1 \in \cA$
  such that:
  \begin{itemize}
  \item for any~$E \in \cA$ with~$\mu_{-}(E) \geq \lambda$ there exists an exact sequence
  \[ P_0^{a_0} \to P_1^{a_1} \to E \oplus E^\prime \to 0 \]
  for some object~$E^\prime \in \cA$;
  \item for any~$E \in \cA$ with~$\mu_{+}(E) < \lambda$ there exists an exact sequence
  \[ 0 \to E \oplus E^{\prime \prime} \to Q_0^{a_0} \to Q_1^{a_1}, \]
  for some object~$E^{\prime \prime} \in \cA$ ;
  \item Each of the four objects $P_0, P_1, Q_0, Q_1$ satisfies $\mu_{+} < \infinity$.
  \end{itemize}
  If there exists an exact autoequivalence~$\phi\colon \cA \to \cA$ such that~$\mu(\phi(-)) = \mu(-) + \delta$ for some positive number~$\delta > 0$, then the pair~$(\cA, \mu)$ satisfies the uniform presentation property.
\end{lemma}

\begin{proof}
  Let $\lambda_{-}^\prime < \lambda^\prime < \lambda_{+}^\prime$ be a triple of rational numbers. Pick an integer $k \in \ZZ$ so that
  \[ \begin{aligned}
    k \cdot \delta > \max(& \lambda - \lambda^{\prime}_{-},
      \mu_{+}(P_0) - \lambda^\prime_{-},
      \mu_{+}(P_1) - \lambda^\prime_{-}, \\
      & \lambda_{+}^\prime - \lambda,
      \lambda_{+}^\prime -  \mu_{-}(Q_0),
      \lambda_{+}^\prime -  \mu_{-}(Q_1))
  \end{aligned} \]

  Assume that $E \in \cA$ is an object with $\mu_{-}(E) \geq \lambda^\prime$. Then $\phi^{k}(E)$ satisfies
  \[ \mu_{-}(\phi^{k}(E)) = \mu_{-}(E) + k \delta > \lambda^\prime + \lambda - \lambda^{\prime}_{-}. \]
  Since $\lambda^\prime - \lambda^{\prime}_{-}$ is positive, this shows that $\mu_{-}(\phi^{k}(E)) \geq \lambda$ and thus by assumption there exists a presentation
  \[ P_0^{a_0} \to P_1^{a_1} \to \phi^{k}(E) \oplus E^\prime \to 0. \]
  Applying the exact autoequivalence $\phi^{-k}$ we get
    \begin{equation}
      \label{eq:twisted_nonuniform_p}
      (\phi^{-k}(P_0))^{a_0} \to (\phi^{-k}(P_1))^{a_1} \to E \oplus \phi^{-k}(E^\prime) \to 0.
    \end{equation}
  Note that by assumption we have
  \[ \mu_{+}(\phi^{-k}(P_1)) = \mu_{+}(P_1) - k \delta < \mu_{+}(P_1) - (\mu_{+}(P_1) - \lambda^\prime_{-}) = \lambda^\prime_{-}, \]
  and similarly for $P_0$. Thus the presentation (\ref{eq:twisted_nonuniform_p}) demonstrates that the first part of Definition~\ref{def:uniform_presentation_property} holds for $\cA$ and an arbitrary pair of constants $\lambda^\prime_{-} < \lambda^\prime$. We leave the second part of Definition~\ref{def:uniform_presentation_property} to the patient reader (use a presentation for $\phi^{-k}(E)$).
\end{proof}

Now we can check that the usual curves are curve-like in our sense.

\begin{lemma}
  \label{lem:curves_are_curvelike}
  Let $C$ be a smooth projective curve. Then the category $\Coh(C)$ with the standard slope function is a curve-like category.
\end{lemma}

\begin{proof}
  The category $\Coh(C)$ is hereditary since $C$ is smooth of dimension one. The Harder--Narasimhan property with respect to the slope $\mu$ is proved in any reference about stable sheaves on curves such as the book~\cite{le-potier-vector-bundles}. The $\Ext^1$-vanishing is also standard: if $E_1$ and $E_2$ are semistable vector bundles on $C$, then by Serre duality there is an isomorphism
  \[ \Ext^1_{C}(E_1, E_2) \caniso \Hom_{C}(E_2, E_1 \otimes \omega_C)^\dual, \]
  and the bundle $E_1 \otimes \omega_C$ is semistable, so if $\mu(E_2) > \mu(E_1) + \mu(\omega_C)$, the space vanishes. Finally, the uniform presentation property for $\Coh(C)$ follows by applying Lemma~\ref{lem:nonuniform_presentation_property} to Orlov's main lemmas~\cite[Main~Lemma~8, Lemma~7]{orlov-curves}.
\end{proof}

Orbifold curves in the sense of~\cite{bhaduri-goldberg-robotis-dimension-curves} also provide examples of curve-like categories. We will not need an in-depth familiarity with stacks and orbifolds in this section since all meaningful work is performed in the paper~\cite{bhaduri-goldberg-robotis-dimension-curves} and its foundation in \cite{taams-sheaves-stacky}. Here we just syntactically reinterpret the notation and the definitions.

\begin{definition}[{\cite[Sec.~2]{bhaduri-goldberg-robotis-dimension-curves}}]
  \label{def:orbifold_curve}
  An \textit{orbifold curve} $\mathcal{X}$ is a dimension one nonsingular separated Deligne--Mumford stack of finite type over a field $k$ with generically trivial stabilizers. We say that $\mathcal{X}$ is \textit{tame} if the orders of the stabilizer groups are coprime to the characteristic of the base field $k$. We say that $\mathcal{X}$ is \textit{smooth and projective} if the base curve $X$ of its coarse moduli space $\pi\colon \mathcal{X} \to X$ is smooth and projective.
\end{definition}

\begin{proposition}
  Let~$\mathcal{X}$ be a tame, smooth, and projective orbifold curve. Then the category~$\Coh(\mathcal{X})$ with the slope function~$\mu\colon \Coh(\mathcal{X}) \to \QQ \cup \{\infinity\}$ defined as in \cite[Def.~2.14]{bhaduri-goldberg-robotis-dimension-curves} is a curve-like abelian category.
\end{proposition}

\begin{proof}
  We check all conditions of Definition~\ref{def:curve_like_category} one by one. The category $\Coh(\mathcal{X})$ is hereditary by \cite[Lem.~2.9]{bhaduri-goldberg-robotis-dimension-curves}. Each nonzero object of $\Coh(\mathcal{X})$ admits a finite Harder--Narasimhan filtration by \cite[Prop.~2.15]{bhaduri-goldberg-robotis-dimension-curves}. Any coherent sheaf in $\Coh(\mathcal{X})$ is a direct sum of a torsion sheaf and a vector bundle by \cite[Lem.~2.11]{bhaduri-goldberg-robotis-dimension-curves}. By the definition of the slope function a coherent sheaf has infinite slope if and only if it is a torsion sheaf.

  Let us show that there exists a constant~$M$ such that if~$A_1, A_2 \in \Coh(\mathcal{X})$ are semistable objects satisfying the slope inequality~$\mu(A_1) + M < \mu(A_2)$, then~$\Ext^1_{\Coh(\mathcal{X})}(A_1, A_2) = 0$. If~$A_2$ is a torsion sheaf, the strict inequality of slopes implies that~$A_1$ must be a vector bundle and then the vanishing is automatic. If both~$A_1$ and~$A_2$ are vector bundles, then by Serre duality for tame smooth projective Deligne--Mumford stacks~\cite[Thm.~6.4]{bergh-lunts-schnurer} there is an isomorphism
  \[ \Ext^1_{\mathcal{X}}(A_1, A_2) \caniso \Hom_{\mathcal{X}}(A_2, A_1 \otimes \omega_{\mathcal{X}})^\dual, \]
  where~$\omega_{\mathcal{X}}$ is a line bundle. The twist~$A_1 \otimes \omega_{\mathcal{X}}$ is a semistable vector bundle~\cite[Prop.~2.16]{bhaduri-goldberg-robotis-dimension-curves} with slope~$\mu(A_1) + \mu(\omega_{\mathcal{X}})$, so any choice of the constant~$M > \mu(\omega_{\mathcal{X}})$ works.

  The last remaining part of Definition~\ref{def:curve_like_category} we need to check, the uniform presentation property (Definition~\ref{def:uniform_presentation_property}), is essentially proved in \cite[Lem.~3.7, Lem.~3.5]{bhaduri-goldberg-robotis-dimension-curves}. Let~$g$ denote the genus of the coarse moduli space~$X$, and let~$n$ be the number of stacky points on~$\mathcal{X}$. The referenced lemmas establish the uniform presentation property for the slope threshold\footnote{The argument in the cited lemmas is written under the global assumption that the coarse moduli space of~$\mathcal{X}$ is a curve of positive genus (\cite[Hyp.~3.2]{bhaduri-goldberg-robotis-dimension-curves}), but it is easy to check that the same argument works for rational orbifold curves as well if we take~$\lambda = 4 + 2 n$.}~$\lambda = 4 \max(g, 1) + 2 n$, producing, for some vector bundles~$L, \mathcal{E} \in \Coh(\mathcal{X})$ defined in \cite[Hyp.~3.2]{bhaduri-goldberg-robotis-dimension-curves}, the four objects
  \[ P_0 = L^\dual \otimes \mathcal{E}, \quad P_1 = \mathcal{E}, \quad Q_0 = L \otimes \mathcal{E}^\dual, \quad Q_1 = L^2 \otimes \mathcal{E}^\dual. \]

  Since the projective orbifold curve~$\mathcal{X}$ admits a line bundle of positive degree (e.g., pulled back along the coarse moduli morphism~$\pi\colon \mathcal{X} \to X$), using the twist by that line bundle as an autoequivalence for Lemma~\ref{lem:nonuniform_presentation_property} shows that the uniform presentation property holds for~$(\Coh(\mathcal{X}), \mu)$, which completes the proof.
\end{proof}

\section{Orlov's construction}
\label{sec:orlov_construction}

The key insight of Orlov's paper \cite{orlov-curves} is that for any curve-like abelian category we can find a strong generator for the bounded derived category with generating time at most one. Orlov does not construct a specific canonical generator, the construction depends on several arbitrary choices. Unfortunately, for the proof of the main theorem~\ref{thm:main_theorem} we have to keep track of all these choices. As such, in the statements of the lemmas below we have to expose a lot of notation that in the ideal world would be hidden in the body of proofs. In our argument we deal with multiple curve-like categories at once, and we will have to make quite different choices in each of them in a particular compatible way.

Due to this issue, the statements of the lemmas below are more notation-heavy than one could hope. It could be helpful to keep in mind that none of the inequalities between the auxiliary parameters we would encounter are particularly precise; we mostly want some number to be ``much smaller'' or ``much larger'' than some other number, and we never need simultaneous upper and lower bounds. For example, an arbitrary triple $\lambda_{-} < \lambda < \lambda_{+}$ of rational numbers in the statement of the next lemma should be read as ``fix some $\lambda$, then choose a sufficiently small $\lambda_{-}$ and a sufficiently large $\lambda_{+}$''.

\begin{lemma}
  \label{lem:orlov_argument_for_curvelike_categories}
  Let $(\cA, \mu)$ be a curve-like abelian category. Let $\lambda_{-} < \lambda < \lambda_{+}$ be a triple of rational numbers. Let $P_0, P_1, Q_0, Q_1 \in \cA$ be the four objects satisfying the conditions from Definition~\ref{def:uniform_presentation_property}, where $\lambda$ is taken to be the slope threshold, we have taken $P_0, P_1$ to have the maximal HN slope less than $\lambda_{-}$ and $Q_0, Q_1$ to have the minimal HN slope larger than $\lambda_{+}$.
  Then for any object $A \in \cA$ in the abelian category, considered as an object in the derived category $D^{b}(\cA)$, there exists a distinguished triangle
  \[ L(A) \to A \oplus A^\prime \to R(A) \to L(A) [1], \]
  where $A^\prime \in D^{b}(\cA)$ is some object, and $L(A)$ and $R(A)$ are objects in $D^{b}(\cA)$ of the form
  \[ L(A) \iso P_1^{a_1} \oplus Q_1^{a_2}[-1], \quad R(A) \iso P_0^{a_3}[1] \oplus Q_0^{a_4} \]
  for some multiplicities $a_1, \ldots, a_4$. Moreover, for the induced maps on the zeroth cohomology sheaves
  \[ l(A)\colon \cH^0(L(A)) \iso P_1^{a_1} \to A \quad \text{and} \quad r(A)\colon A \to \cH^{0}(R(A)) \iso Q_0^{a_4} \]
  we have $\mu_{-}(\im l(A)) \geq \lambda$ and $\mu_{+}(\im r(A)) < \lambda$.
\end{lemma}

\begin{proof}
  The argument is a direct translation of the strategy from Orlov's paper~\cite{orlov-curves} (also see the appendix of \cite{bhaduri-goldberg-robotis-dimension-curves}). For an object $A \in \cA$ consider the short exact sequence
    \begin{equation}
      \label{eq:orlov_argument_main_split}
      0 \to A^{+} \to A \to A^{-} \to 0,
    \end{equation}
  where $A^{+}$ is the largest Harder--Narasimhan subobject of $A$ with $\mu_{-}(A^{+}) \geq \lambda$. Then by Definition~\ref{def:uniform_presentation_property} we have two presentations
  \[ P_0^{a_3} \to P_1^{a_1} \to A^{+} \oplus (A^{+})^\prime \to 0 \quad \text{and} \quad 0 \to A^{-} \oplus (A^{-})^\prime \to Q_0^{a_4} \to Q_1^{a_2}, \]
  where we arbitrarily choose indices for the multiplicities $a_1, a_2, a_3, a_4$ in the order compatible with the statement above. The extension class in $\Ext^1_{\cA}(A^{-}, A^{+})$ corresponding to the short exact sequence~(\ref{eq:orlov_argument_main_split}) trivially extends to a class in
  \[ \Ext^1_{\cA}(A^{-} \oplus (A^{-})^\prime, A^{+} \oplus (A^{+})^\prime), \]
  and then can be lifted to a class $\xi \in \Ext^1_{\cA}(Q_0^{a_4}, P_1^{a_1})$ since the category $\cA$ is hereditary. The class $\xi$ lets us define a morphism
    \begin{equation}
      \label{eq:orlov_argument_gluing_morphism}
      P_0^{a_3} [1] \oplus Q_0^{a_4} \to P_1^{a_1} [1] \oplus Q_1^{a_2}
    \end{equation}
  in the derived category $D^{b}(\cA)$ via an upper-triangular matrix with the map $\xi\colon Q_0^{a_4} \to P_1^{a_1} [1]$ above the diagonal. Basic homological algebra then implies that the cone of the map~(\ref{eq:orlov_argument_gluing_morphism}) contains $A[1]$ as a direct summand, which after a shift completes the argument.
\end{proof}

\begin{remark}
  \label{rem:orlov_component_triangle}
  The distinguished triangle
  \[ L(A) \to A \oplus A^\prime \to R(A) \to L(A)[1] \]
  introduced in Lemma~\ref{lem:orlov_argument_for_curvelike_categories} is important for the arguments below. It sometimes plays the role of a projection triangle from the theory of semi-orthogonal decompositions. Since the category $\cA$ is hereditary, for any object $A^\bullet \in D^{b}(\cA)$ we can use the splitting $A^{\bullet} \iso \oplus_{i \in \ZZ} A^i [-i]$ into a direct sum of shifts of objects of the abelian category to define a distinguished triangle
  \[ L(A^\bullet) \to A^\bullet \oplus (A^\prime)^\bullet \to R(A^\bullet) \to L(A^\bullet)[1] \]
  as the direct sum of shifts of triangles over each $A^i$. Note that the splitting of $A^\bullet$ is not canonical, so $L(-)$ and $R(-)$ as defined here are not functors. For convenience of notation it is useful to assume that $L(-)$ and $R(-)$ (strictly) commute with shifts in the derived category, which of course can be arranged. Below we sometimes refer to $L(-)$ and $R(-)$ as operators due to the lack of a better word.
\end{remark}

The next lemma is the technical core of this paper. It concerns compatibility between Orlov's constructions in two different curve-like categories with an exact functor between them. Specifically, under some numerical assumptions the lemma shows the vanishing of a particular morphism constructed using the distinguished triangles from Remark~\ref{rem:orlov_component_triangle} for the two curve-like categories. The complicated statement of the lemma may become easier to grasp after reading the overview of the full proof of Theorem~\ref{thm:main_theorem} in Section~\ref{sec:idea_of_the_proof}. Note that in the lemma we use the same symbol $\mu$ to denote the slope functions of two different categories. The meaning will be clear from context.

Before stating the lemma, we give a definition that lets us compare slopes in two different curve-like categories with an exact functor between them.

\begin{definition}
  \label{def:phi_smaller}
  Let~$(\cA, \mu)$ and~$(\cB, \mu)$ be two curve-like abelian categories, and let~$\Phi\colon \cB \to \cA$ be an exact functor. For a pair~$\lambda_\cA, \lambda_\cB \in \QQ$ of rational numbers we say that:
 \begin{itemize}
 \item~$\lambda_{\cB}$ is \textit{$\Phi$-smaller than~$\lambda_{\cA}$} if for any object~$B \in \cB$ satisfying~$\mu_{+}(B) \leq \lambda_{\cB}$ we have an inequality~$\mu_{+}(\Phi(B)) < \lambda_{\cA}$, and
 \item~$\lambda_{\cB}$ is \textit{$\Phi$-larger than~$\lambda_{\cA}$} if for any object~$B \in \cB$ satisfying~$\mu_{-}(B) \geq \lambda_{\cB}$ we have an inequality~$\mu_{-}(\Phi(B)) > \lambda_{\cA}$.
 \end{itemize}
\end{definition}

\begin{remark}
  Even though~$\lambda_{\cA}$ and~$\lambda_{\cB}$ are both rational numbers, their roles are not symmetric. As the notation suggests, one of them refers to the slope in the category~$\cA$ and the other to the slope in the category~$\cB$. If~$\lambda_{\cB}$ is~$\Phi$-smaller than~$\lambda_{\cA}$, this does not, of course, imply that~$\lambda_{\cA}$ is~$\Phi$-larger than~$\lambda_{\cB}$.
\end{remark}

\begin{remark}
  \label{rem:phi_smaller_may_not_be_smaller}
  Strictly speaking, if~$\lambda_{\cB}$ is~$\Phi$-smaller than~$\lambda_{\cA}$, this does not necessarily imply that the rational number~$\lambda_{\cB}$ is smaller than~$\lambda_{\cA}$. The diagram in the statement of Lemma~\ref{lem:key_lemma} below puts~$\lambda^\prime$ to the left of~$\lambda$ purely for typographical convenience.
\end{remark}

\begin{lemma}
  \label{lem:key_lemma}
  Let $(\cA, \mu)$ and $(\cB, \mu)$ be two curve-like abelian categories. Let $\Phi\colon \cB \to \cA$ be an exact functor. Let $\lambda, \lambda^\prime \in \QQ$ be two rational numbers, and let
  \[ P_0, P_1, Q_0, Q_1 \in \cA \quad \text{and} \quad P_0^\prime, P_1^\prime, Q_0^\prime, Q_1^\prime \in \cB \]
  be the resolving objects from Definition~\ref{def:uniform_presentation_property} corresponding to the slope thresholds $\lambda$ in $\cA$ and $\lambda^\prime$ in $\cB$, respectively. Assume that the following numerical conditions are satisfied:

  \begin{center}
  \begin{tikzpicture}[x=1.2cm, y=1cm]
      \draw[thick] (0,0) -- (10.5,0);
      \foreach \x/\lab in {
          1/{\mu_{+}(P_1)},
          3/{\mu_{-}(\Phi(P'_0))},
          5/{\lambda'},
          6/{\lambda},
          7.5/{\mu_{+}(Q_1)},
          9.5/{\mu_{-}(\Phi(Q'_0))}
      } {
          \fill (\x,0) circle (3pt);
          \node[anchor=base, yshift=11pt] at (\x,0)
              {$\lab$};
      }
  \end{tikzpicture}
  \end{center}

  \begin{enumerate}
    \item $\lambda^\prime$ is $\Phi$-smaller than $\lambda$ in the sense of Definition~\ref{def:phi_smaller};
    \item $\mu_{+}(Q_1) + M_{\cA} < \mu_{-}(\Phi(Q_0^\prime))$, where $M_{\cA}$ is the $\Ext$-vanishing constant from Definition~\ref{def:curve_like_category};
    \item $\mu_{+}(P_1) + M_{\cA} < \mu_{-}(\Phi(P_0^\prime))$;
    \item $\mu_{+}(P_1) + M_{\cA} < \mu_{-}(\Phi(Q_0^\prime))$.
  \end{enumerate}
  Then for any pair of objects $A^\bullet \in D^{b}(\cA)$, $B^\bullet \in D^{b}(\cB)$ and any morphism $f\colon A^\bullet \to \Phi(B^\bullet)$ the composition
    \begin{equation}
      \label{eq:gluing_gets_erased}
      L(A^\bullet) \to  A^\bullet \oplus (A^\prime)^{\bullet} \epiarrow A^\bullet \xrightarrow{f} \Phi(B^\bullet) \monoarrow \Phi(B^\bullet \oplus (B^\prime)^\bullet) \to \Phi(R^{\prime}(B^\bullet))
    \end{equation}
  is the zero morphism, where the maps $L(A^\bullet) \to A^\bullet \oplus (A^\prime)^{\bullet}$ and $B^\bullet \oplus (B^\prime)^\bullet \to R^{\prime}(B^\bullet)$ are the maps from Remark~\ref{rem:orlov_component_triangle}, in the categories $D^{b}(\cA)$ and $D^{b}(\cB)$, respectively.
\end{lemma}

Before proceeding to a formal argument, let us sketch what happens in the proof as a guideline. We want to show that a certain map in the derived category $D^{b}(\cA)$ is zero. Using the $\Ext^1$-vanishing slope bound $M_{\cA}$ from Definition~\ref{def:curve_like_category} and the inequalities from the lemma's statement, we reduce the problem to the vanishing of an associated morphism of objects in the abelian category $\cA$. This morphism, which in this overview we will denote by $A_1 \to A_2$, is equal, due to the specific details of the construction in Lemma~\ref{lem:orlov_argument_for_curvelike_categories}, to the composition of three morphisms in $\cA$,
\[ A_1 \to A_1^\prime \to A_2^\prime \to A_2, \]
where $A_1$ and $A_2^\prime$ are ``negative'' objects (i.e., the maximal slopes appearing in their Harder--Narasimhan filtrations are bounded above by an explicit expression), while $A_1^\prime$ and $A_2$ are ``positive'' (in the same sense, the minimal slopes appearing in the Harder--Narasimhan filtration are bounded below). Here the inequalities on the constants from the lemma's statement imply that there are no nonzero maps from the ``positive'' object $A_1^\prime$ to the ``negative'' object $A_2^\prime$. So, even though there are many maps from $A_1$ to $A_2$, the specific map we look at factors through the map $A_1^\prime \to A_2^\prime$, which is necessarily zero.

\begin{proof}
  First, observe that since both categories are hereditary and the functor $\Phi$ is exact, any morphism
  \[ f\colon A^\bullet \iso \oplus_{i \in \ZZ} A^i [-i] \to \Phi(B^\bullet) \iso \oplus_{i \in \ZZ} \Phi(B^i) [-i] \]
  is a sum of maps between cohomology objects. Since by definition the maps $L(A^\bullet) \to A^{\bullet}$ and $B^\bullet \to R^{\prime}(B^\bullet)$ are also direct sums of maps over each cohomology sheaf, it is enough to prove the vanishing of the composition (\ref{eq:gluing_gets_erased}) when both $A^\bullet$ and $B^\bullet$ are shifts of cohomology objects. Again, since $\Phi$ is exact and $\cA$ is a hereditary category, we only need to consider two cases: a morphism of objects in $\cA$ and an $\Ext^1$-class between objects in $\cA$.

  Let us first consider the simpler case where~$A^\bullet = A$ is an object in~$\cA$ and~$B^{\bullet} = B [1]$ is a shift of an object in~$\cB$. Then by the construction in Lemma~\ref{lem:orlov_argument_for_curvelike_categories} the sequence
  \[ L(A) \to A \xrightarrow{f} \Phi(B)[1] \to \Phi(R^{\prime}(B)) [1] \]
  can be identified with the map
    \begin{equation}
      \label{eq:key_lemma_simple_case}
      P_1^{a_1} \oplus Q_1^{a_2}[-1] \to A \to \Phi(B)[1] \to \Phi(P_0^\prime)^{a_3} [2] \oplus \Phi(Q_0^\prime)^{a_4} [1]
    \end{equation}
  for some multiplicities~$a_1, \ldots, a_4$. The case where~$B^{\bullet} = B[1]$ is the simpler one because, as we show below, there are no nonzero maps in~$D^{b}(\cA)$ whatsoever from the left hand side of (\ref{eq:key_lemma_simple_case}) to the right hand side. First, the map is zero on the~$Q_1^{a_2}[-1]$ summand because it is a sum of an~$\Ext^3$-class and an~$\Ext^2$-class, both of which are zero since~$\cA$ is hereditary. Similarly, the map~$P_1^{a_1} \to \Phi(P_0^\prime)^{a_3}[2]$ corresponds to an~$\Ext^2$-class and it's also zero. The only possible non-vanishing component of (\ref{eq:key_lemma_simple_case}) is the class in~$\Ext^1_{\cA}(P_1, \Phi(Q_0^\prime))$. If~$\Phi(Q_0^\prime)$ is a zero object, the map obviously vanishes, so below we assume that~$\Phi(Q_0^\prime) \neq 0$, so that it has a non-vacuous Harder--Narasimhan filtration and well-defined~$\mu_{+}$ and~$\mu_{-}$; in the rest of the proof we silently skip the trivial zero object case several times. By the numerical assumption (4) we have~$\mu_{-}(\Phi(Q_0^\prime)) > \mu_{+}(P_1) + M_{\cA}$,  which by Lemma~\ref{lem:ext_vanishing_constant_non_semistable} implies that~$\Ext^1(P_1, \Phi(Q_0^\prime)) = 0$. We see that the map (\ref{eq:key_lemma_simple_case}) is necessarily zero, and this completes the proof of the case~$B^{\bullet} = B[1]$.

  Now consider the case where~$B^{\bullet} = B$ is a non-shifted object of~$\cB$. Then we look at the sequence
  \[ L(A) \to A \to \Phi(B) \to \Phi(R^{\prime}(B)), \]
  which can be identified with the map
  \[ P_1^{a_1} \oplus Q_1^{a_2}[-1] \to A \to \Phi(B) \to \Phi(P_0^\prime)^{a_3} [1] \oplus \Phi(Q_0^\prime)^{a_4} \]
  for some multiplicities~$a_1, \ldots, a_4$. This map between two direct sums splits into four components. We will see that three of them vanish because the corresponding~$\Ext$-spaces are zero, and the fourth vanishes exclusively due to the specific construction of the maps~$L(A) \to A$ and~$B \to R^{\prime}(B)$ from Lemma~\ref{lem:orlov_argument_for_curvelike_categories}. We consider four components:
  \begin{enumerate}
  \item any map~$Q_1^{a_2}[-1] \to \Phi(P_0^\prime)^{a_3}[1]$ vanishes since the space~$\Ext^2(Q_1, \Phi(P_0^\prime))$ is zero.
  \item any map~$Q_1^{a_2}[-1] \to \Phi(Q_0^\prime)^{a_4}$ vanishes since the space~$\Ext^1_{\cA}(Q_1, \Phi(Q_0^\prime))$ is zero by Lemma~\ref{lem:ext_vanishing_constant_non_semistable} due to the inequality~$\mu_{+}(Q_1) + M_{\cA} < \mu_{-}(\Phi(Q_0^\prime))$ which is the numerical assumption (2);
  \item any map~$P_1^{a_1} \to \Phi(P_0^\prime)^{a_3}[1]$ vanishes since the space~$\Ext^1_{\cA}(P_1, \Phi(P_0^\prime))$ is zero by Lemma~\ref{lem:ext_vanishing_constant_non_semistable} due to the inequality~$\mu_{+}(P_1) + M_{\cA} < \mu_{-}(\Phi(P_0^\prime))$ which is the numerical assumption (3);
  \item finally, the specific map~$P_1^{a_1} \to \Phi(Q_0^\prime)^{a_4}$ we look at by definition factors through the morphism
    \begin{equation}
      \label{eq:key_lemma_final_morphism}
      \im(P_1^{a_1} \to A) \to \Phi(B / \ker (B \to (Q_0^\prime)^{a_4})).
    \end{equation}
  \end{enumerate}
  Here by construction in Lemma~\ref{lem:orlov_argument_for_curvelike_categories} the image of the morphism~$P_1^{a_1} \to A$ appearing on the left hand side is the subobject~$A^{\geq \lambda} \subset A$ with~$\mu_{-}(A^{\geq \lambda}) \geq \lambda$, and the right hand side object is the application of the functor~$\Phi$ to the image of the morphism
  \[ B \epiarrow B^{< \lambda^\prime} \monoarrow (Q_0^\prime)^{a_4}, \]
  where we have~$\mu_{+}(B^{< \lambda^\prime}) < \lambda^\prime$. The numerical assumption (1) says that~$\lambda^\prime$ is~$\Phi$-smaller than~$\lambda$, which means that the object
  \[ \Phi(B / \ker (B \to (Q_0^\prime)^{a_4})) \]
  has~$\mu_{+} < \lambda$. In other words, the domain of the map~(\ref{eq:key_lemma_final_morphism}) has~$\mu_{-} \geq \lambda$, while the codomain has~$\mu_{+} < \lambda$. Now by Definition~\ref{def:slope_function} of the slope function the standard properties of slope-semistable objects imply that the map~(\ref{eq:key_lemma_final_morphism}) is zero, and hence the map~$P_1^{a_1} \to \Phi(Q_0^\prime)^{a_4}$, which factors through~(\ref{eq:key_lemma_final_morphism}), is also zero.
\end{proof}

Before proceeding, we observe that Definition~\ref{def:slope_compatible_functor} of a slope-compatible functor $\Phi$ ensures that we can find sufficiently many pairs of slopes which are comparable in the sense of Definition~\ref{def:phi_smaller}:

\begin{lemma}
  \label{lem:phi_larger_smaller_exist}
  Let $(\cA, \mu)$ and $(\cB, \mu)$ be two curve-like abelian categories, and let $\Phi\colon \cB \to \cA$ be a slope-compatible functor. For any $\lambda_{\cA} \in \QQ$ there exists some $\lambda_{\cB} \in \QQ$ so that $\lambda_{\cB}$ is $\Phi$-smaller than $\lambda_{\cA}$, and for any $\lambda_{\cA}^\prime \in \QQ$ there exists some $\lambda_{\cB}^\prime \in \QQ$ so that $\lambda_{\cB}^\prime$ is $\Phi$-larger than $\lambda_{\cA}^\prime$.
\end{lemma}

\begin{proof}
  We prove the first statement by contradiction. Fix~$\lambda_{\cA} \in \QQ$. For each integer~$n \in \ZZ_{\geq 1}$, if~$-n$ is not~$\Phi$-smaller than~$\lambda_{\cA}$, then by definition there exists an object~$B_n \in \cB$ satisfying~$\mu_{+}(B_n) \leq -n$ such that~$\mu_{+}(\Phi(B_n)) \geq \lambda_{\cA}$. Then the sequence~$B_1, B_2, \ldots \in \cB$ has the property that~$\mu_{+}(B_i) \to -\infinity$, which by the definition of a slope-compatible functor implies that~$\mu_{+}(\Phi(B_i))$ also approaches negative infinity, but this is a contradiction. The second statement is proved in a similar way.
\end{proof}

An attentive reader looking at the numerical conditions (2)--(4) in Lemma~\ref{lem:key_lemma} may observe that since the choice of the resolving objects $P_\bullet, Q_\bullet, P^{\prime}_\bullet, Q^{\prime}_\bullet$ in Lemma~\ref{lem:orlov_argument_for_curvelike_categories} is governed by an arbitrary set of constants, when the functor $\Phi$ is assumed to be slope-compatible a wise choice of constants using Lemma~\ref{lem:phi_larger_smaller_exist} may guarantee that all conditions of Lemma~\ref{lem:key_lemma} hold. This is in fact true, and this underlies the proof of Theorem~\ref{thm:main_theorem} in Section~\ref{sec:main_proof}.

\section{The idea of the proof}
\label{sec:idea_of_the_proof}

To illustrate a general idea behind the proof of Theorem~\ref{thm:main_theorem}, let us discuss in excessive detail a basic example: why does the product surface $S = \PP^1 \times \PP^1$ have Rouquier dimension two, and why does a similar argument fail to prove that the product surface $Y = C \times \PP^1$, where $C$ is a curve of positive genus, also has Rouquier dimension two? This section of the paper could be skipped if you prefer raw mathematical statements and arguments to long expository examples, but if one were to explain the proof of Theorem~\ref{thm:main_theorem} during a talk, it is this section's content that would be discussed rather than the intricacies of the proof presented in the next Section~\ref{sec:main_proof}. The mechanism we use was first applied in Elagin's proof that orbifold projective lines have Rouquier dimension one~\cite[Lem.~6.2]{elagin-calculating-dimensions}.


Let $\OO_{S}(H)$ denote the pullback of $\OO_{\PP^1}(1)$ along the first projection and let $\OO_{S}(h)$ be the pullback of $\OO_{\PP^1}(1)$ along the second projection. By the relative version of Beilinson's full exceptional collection we have a semi-orthogonal decomposition
\[ D(S) = \langle D(\PP^1), D(\PP^1)(h) \rangle = \langle \OO_{S}, \OO_{S}(H), \OO_{S}(h), \OO_{S}(H + h) \rangle. \]

An exceptional collection of length four guarantees that the category~$D(S)$ has Rouquier dimension at most three, so what lets us improve the dimension bound to two? Consider a single object~$F \in D(S)$. By the general theory of semi-orthogonal decompositions the object~$F$ fits into a tower
\[ 0 = F_4 \to F_3 \to F_2 \to F_1 \to F_0 = F \]
such that
\[ \begin{aligned}
  & \Cone(F_4 \to F_3) \in \add(\OO_{S}(H+h)), \quad && \Cone(F_3 \to F_2) \in \add(\OO_{S}(h)), \\
  & \Cone(F_2 \to F_1) \in \add(\OO_{S}(H)), \quad && \Cone(F_1 \to F_0) \in \add(\OO_{S}).
\end{aligned} \]
Now let us concentrate on the middle part of the tower, the maps~$F_3 \to F_2 \to F_1$. By the octahedral axiom we have a distinguished triangle
  \begin{equation}
    \label{eq:two_cone_filtration}
    \Cone(F_3 \to F_2) \to \Cone(F_3 \to F_2 \to F_1) \to \Cone(F_2 \to F_1) \xrightarrow{\xi} \Cone(F_3 \to F_2)[1].
  \end{equation}
The gluing morphism~$\xi$ is a map from an object in~$\add(\OO_{S}(H))$ to an object in~$\add(\OO_{S}(h))$. But since the objects~$\OO_{S}(H)$ and~$\OO_{S}(h)$ are orthogonal in the derived category~$D(S)$, we conclude that the map~$\xi$ is zero. But that means that the triangle (\ref{eq:two_cone_filtration}) splits into a direct sum. Thus if we skip the object~$F_2$ in the tower corresponding to~$F$, we obtain a smaller tower
\[ 0 = F_4 \to F_3 \to F_1 \to F_0 = F \]
such that
\[ \begin{aligned}
  & \Cone(F_4 \to F_3) \in \add(\OO_{S}(H+h)), \\
  & \Cone(F_3 \to F_1) \in \add(\OO_{S}(h) \oplus \OO_{S}(H)), \\
  & \Cone(F_1 \to F_0) \in \add(\OO_{S}).
\end{aligned} \]
Now this of course means that an arbitrary object~$F \in D(S)$ can be constructed using at most two cones using the generator
\[ \OO_{S} \oplus \OO_{S}(H) \oplus \OO_{S}(h) \oplus \OO_{S}(H+h), \]
and this confirms that~$\rdim D(S) = 2$.

Let us codify the observation we used in the argument above.

\begin{definition}
  \label{def:tower_split}
  Let $T$ be a triangulated category, and let
  \[ 0 = F_m \to F_{m-1} \to \ldots \to F_2 \to F_1 \to F_0 = F \]
  be a sequence of maps in $T$. We will often refer to such sequences as towers for the object $F$. We say that a tower is \textit{split at $F_i$} if in the distinguished triangle
  \[ \Cone(F_{i+1} \to F_i) \to \Cone(F_{i+1} \to F_{i-1}) \to \Cone(F_i \to F_{i-1}) \xrightarrow{\xi} \Cone(F_{i+1} \to F_{i})[1] \]
  the gluing morphism $\xi$ is zero.
\end{definition}

Now let us compare the simple case above with a more general product surface~$Y = \PP^1 \times C$, with the projection map~$\pi\colon Y \to C$. Then the pullback functor~$\pi^*\colon D(C) \to D(Y)$ is fully faithful, and we have a natural semi-orthogonal decomposition
\[ D(Y) = \langle \pi^* D(C), \pi^* D(C)(h) \rangle, \]
where~$\OO_{Y}(h)$ is the pullback of the line bundle~$\OO_{\PP^1}(1)$ along the projection~$Y \to \PP^1$. Let~$F \in D(Y)$ be an arbitrary object. The semi-orthogonal decomposition provides a tower for~$F$:
 \begin{equation}
   \label{eq:two_step_tower_illustration}
   0 = F_2 \to F_1 \to F_0 = F.
 \end{equation}
We define two objects~$A^{\bullet}, B^{\bullet} \in D(C)$ by the isomorphisms~$\Cone(F_2 \to F_1) \iso \pi^*(B^{\bullet})(h)$ and~$\Cone(F_1 \to F_0) \iso \pi^*(A^{\bullet})$.

Choose some auxiliary parameters~$\lambda_{-} < \lambda < \lambda_{+}$ for the construction of an Orlov-style generator in the curve-like category~$D(C)$, as in Lemma~\ref{lem:orlov_argument_for_curvelike_categories} (and Remark~\ref{rem:orlov_component_triangle}). As a result, we get, for the object~$A^\bullet \in D(C)$, a distinguished triangle
\[ L(A^\bullet) \to A^{\bullet} \oplus (A^\prime)^{\bullet} \to R(A^\bullet) \to L(A^\bullet) [1], \]
and an analogous distinguished triangle for the object~$B^{\bullet}$.
Let~$\widetilde{F}$ be the direct sum
\[
    F \oplus \pi^*((A^\prime)^{\bullet}) \oplus \pi^*((B^\prime)^{\bullet})(h).
\]
Then~$\widetilde{F}$ admits a four-step tower refining (\ref{eq:two_step_tower_illustration}):
\[ 0 = \widetilde{F}_4 \to \widetilde{F}_3 \to \widetilde{F}_2 \to \widetilde{F}_1 \to \widetilde{F}_0 = \widetilde{F}, \]
in the sense that
\[ \begin{aligned}
  & \Cone(\widetilde{F}_4 \to \widetilde{F}_2) \iso \pi^*(B^\bullet \oplus (B^\prime)^\bullet)(h) \iso \Cone(F_2 \to F_1) \oplus \pi^*((B^\prime)^\bullet)(h) , \\
  & \Cone(\widetilde{F}_2 \to \widetilde{F}_0) \iso \pi^*(A^\bullet \oplus (A^\prime)^\bullet) \iso \Cone(F_1 \to F_0) \oplus \pi^*((A^\prime)^\bullet) ,
\end{aligned} \]
and the consecutive cones are
\[ \begin{aligned}
  & \Cone(\widetilde{F}_4 \to \widetilde{F}_3) \iso \pi^*(L(B^\bullet))(h), \quad && \Cone(\widetilde{F}_3 \to \widetilde{F}_2) \iso \pi^*(R(B^\bullet))(h), \\
  & \Cone(\widetilde{F}_2 \to \widetilde{F}_1) \iso \pi^* L(A^\bullet), \quad && \Cone(\widetilde{F}_1 \to \widetilde{F}_0) \iso \pi^* R(A^\bullet).
\end{aligned} \]
If we could prove that the tower for~$\widetilde{F}$ is split at~$\widetilde{F}_2$, as we did for the case of~$\PP^1 \times \PP^1$, we would immediately conclude that~$\rdim Y = 2$. By Definition~\ref{def:tower_split} the splitting in question is the vanishing of the gluing morphism
  \begin{equation}
    \label{eq:gluing_morphism_illustration}
    \pi^* L(A^\bullet) \to \pi^*(R(B^\bullet))(h)[1].
  \end{equation}
In the case of~$\PP^1 \times \PP^1$ it was easy to show that the gluing morphism is zero, but the general case is more complicated for several reasons.

First and foremost: the objects~$\pi^* L(A^\bullet)$ and~$\pi^*(R(B^\bullet))(h)$ cannot be arranged to be orthogonal in the derived category, unlike the case of~$\OO_{S}(h)$ and~$\OO_{S}(H)$. A necessary condition for the orthogonality would be the vanishing
\[ \Ext^{\bullet}_{D(C)}(L(A^\bullet), R(B^\bullet)) = 0, \]
but it is extremely rare for two objects in the derived category of a curve of positive genus to be semi-orthogonal. For instance, by construction in Lemma~\ref{lem:orlov_argument_for_curvelike_categories} the object~$L(A^{\bullet})$ is a direct sum of shifts of several copies of the auxiliary resolving objects~$P_1$ and~$Q_1$, and if both~$P_1$ and~$Q_1$ appear in the direct sum with nonzero multiplicities, then the only object semi-orthogonal to the object~$L(A^\bullet)$ is the zero object. As such, to show that the tower splits at~$\widetilde{F}_2$, we have to prove that a specific gluing map vanishes, not that it lies in the zero~$\Ext$-space.

What is worse, the gluing morphism (\ref{eq:gluing_morphism_illustration}) as defined above is not, in general, zero. Surprisingly, this problem can be circumvented. The breakthrough idea discovered and fully implemented by an AI (Claude Fable 5) is that instead of choosing a single Orlov-style generator in~$D(C)$ and using it for both components,~$\pi^* D(C)$ and~$\pi^* D(C) (h)$, of the semi-orthogonal decomposition of~$D(C \times \PP^1)$, we can use two different generators for those two copies of the category~$D(C)$. The effect is, instead of using the complementary operations~$L(-)$ and~$R(-)$ from Lemma~\ref{lem:orlov_argument_for_curvelike_categories} on the two sides of the gluing morphism (\ref{eq:gluing_morphism_illustration}), we would need to prove the vanishing of the map
\[ \pi^* L(A^\bullet) \to \pi^*(R^{\prime}(B^\bullet))(h)[1], \]
where the operation~$R^{\prime}(-)$ has nothing to do with the operation~$L(-)$. The AI proceeded to demonstrate that the freedom we have in choosing~$R^{\prime}(-)$ is sufficient to arrange the choices so that the gluing morphism necessarily vanishes for an arbitrary choice of~$F \in D(Y)$. In the next section, we will rigorously explain how this idea actually works and how it provides a proof of Theorem~\ref{thm:main_theorem}.

\section{Proof of the main theorem}
\label{sec:main_proof}

Recall the statement of the main theorem:

\begin{theorem}[{Theorem~\ref{thm:main_theorem}}]
  \label{impl:main_theorem}
  Let~$T$ be a triangulated category which admits a semi-orthogonal decomposition
  \[ T = \langle D^{b}(\cA_1), D^{b}(\cA_2), \ldots, D^{b}(\cA_n) \rangle \]
  where each~$\cA_i$ admits a slope function~$\mu_i$ such that the pair~$(\cA_i, \mu_i)$ is a curve-like abelian category. Assume, moreover, that for each~$i < n$ the adjacent gluing functor
  \[ B_{i, i+1}\colon D^{b}(\cA_{i+1}) \to D^{b}(\cA_{i}) \]
  is the derived functor of some slope-compatible (exact) functor~$\Phi_{i, i+1}\colon \cA_{i+1} \to \cA_{i}$ between~$(\cA_{i+1}, \mu_{i+1})$ and~$(\cA_i, \mu_i)$. Then the Rouquier dimension of~$T$ is at most~$n$.
\end{theorem}

When reading the proof below, it may be worth concentrating on the case $n = 2$ first. In this case there is only a single gluing functor and the notation simplifies a lot.

\begin{proof}
  For each~$i = 1, \ldots, n$ let~$M_i$ be the Ext-vanishing bound for the category~$\cA_i$ as in Definition~\ref{def:curve_like_category}.
  We will construct a strong generator with generating time at most~$n$ in the category~$T$ by carefully selecting, in each category $\cA_i$, the resolving objects~$P_{i, 0}, P_{i, 1}, Q_{i, 0}, Q_{i, 1} \in \cA_{i}$ from Definition~\ref{def:uniform_presentation_property}. Our first goal is to choose the resolving objects in a way such that the conditions of Lemma~\ref{lem:key_lemma} are satisfied for each consecutive pair $\cA_{i}, \cA_{i+1}$.

  The objects depend on the constants~$\lambda_{i, -}, \lambda_{i}, \lambda_{i, +}$ chosen for each component~$\cA_i$. First, let us select the slope thresholds~$\lambda_1, \ldots, \lambda_{n}$ for~$\cA_1, \ldots, \cA_{n}$. Choose~$\lambda_1 \in \QQ$ arbitrarily. Since the functor~$\Phi_{1, 2}$ is slope-compatible, by Lemma~\ref{lem:phi_larger_smaller_exist} there exists some~$\lambda_2 \in \QQ$ which is~$\Phi_{1, 2}$-smaller than~$\lambda_1$. We continue in the same fashion: assuming that~$\lambda_i \in \QQ$ is already chosen, we use the slope-compatibility of the functor~$\Phi_{i, i+1}$ and Lemma~\ref{lem:phi_larger_smaller_exist} to choose~$\lambda_{i+1} \in \QQ$ which is~$\Phi_{i, i+1}$-smaller than~$\lambda_i$. We obtain a sequence of numbers
  \[ \lambda_n, \lambda_{n-1}, \ldots, \lambda_2, \lambda_1 \]
  such that for any~$k = 2, \ldots, n$ we have~$\lambda_{k}$~$\Phi_{k-1, k}$-smaller than~$\lambda_{k-1}$.

  Next, for each~$i$, we want to select the objects~$P_{i, 0}, P_{i, 1} \in \cA_{i}$ from Definition~\ref{def:uniform_presentation_property} applied to the category~$\cA_{i}$. Note that the definition allows us to supply an arbitrary slope bound~$\lambda_{i, -}$ and guarantees that the selected objects~$P_{i, 0}, P_{i, 1}$ would have the maximal HN slope smaller than~$\lambda_{i, -}$. We will call this number the \textit{$P$-slope bound} for brevity. We choose the objects iteratively, starting from the final component~$\cA_n$. First set the~$P$-slope bound~$\lambda_{n, -}$ to be any number smaller than~$\lambda_n$. Choose some objects~$P_{n, 0}, P_{n, 1} \in \cA_{n}$ satisfying the first part of Definition~\ref{def:uniform_presentation_property} applied to~$\cA_{n}$ with slope threshold~$\lambda_n$ so that those objects have maximal HN slope smaller than~$\lambda_{n, -}$. Then choose the penultimate~$\lambda_{n-1, -}$ in a way that~$\lambda_{n-1, -} + M_{n-1}$ is smaller than $\lambda_{n-1}$ and smaller than any slope occurring in the Harder--Narasimhan filtrations of the objects~$\Phi_{n-1, n}(P_{n, \bullet})$, i.e., satisfying the inequality
  \[ \lambda_{n-1, -} < \min(\lambda_{n-1}, \mu_{n-1, -}(\Phi_{n-1, n}(P_{n, 0})), \mu_{n-1, -}(\Phi_{n-1, n}(P_{n, 1}))) - M_{n-1}. \]
  Select the objects~$P_{n-1, 0}, P_{n-1, 1} \in \cA_{n-1}$ from the first part of Definition~\ref{def:uniform_presentation_property} applied to~$\cA_{n-1}$ with slope threshold~$\lambda_{n-1}$ such that their maximal HN slopes are smaller than~$\lambda_{n-1, -}$. Continue the process: for each~$k = n-1, n-2, \ldots, 1$, assuming that the objects~$P_{k+1, 0}, P_{k+1, 1} \in \cA_{k+1}$ are already selected, set the~$k$-th~$P$-slope bound to be any number satisfying the inequality
  \[ \lambda_{k, -} < \min(\lambda_k, \mu_{k, -}(\Phi_{k, k+1}(P_{k+1, 0})), \mu_{k, -}(\Phi_{k, k+1}(P_{k+1, 1}))) - M_k, \]
  and choose any~$P_{k, 0}, P_{k, 1} \in \cA_{k}$ as above, using the constants~$\lambda_k$ for the slope threshold and~$\lambda_{k, -}$ for the upper bound on the maximal HN slopes of~$P_{k, \bullet}$.

  The selection process for the objects~$Q_{i, 0}, Q_{i, 1} \in \cA_{i}$ goes in the opposite order and it is slightly different since we need Lemma~\ref{lem:phi_larger_smaller_exist} in order to make consistent choices. First select the objects~$Q_{1, 0}, Q_{1, 1} \in \cA_{1}$ with minimal HN-slopes larger than~$\lambda_1$. Then for each~$k = 2, \ldots, n$, assuming that the objects~$Q_{k-1, 0}, Q_{k-1, 1} \in \cA_{k-1}$ are already selected, choose the~$Q$-slope bound $\lambda_{k, +}$ for the category $\cA_{k}$ as any number which is $\Phi_{k-1, k}$-larger than the rational number
  \[ \max(\mu_{k-1, +}(Q_{k-1, 0}), \mu_{k-1, +}(Q_{k-1, 1})) + M_{k-1}. \]
  Such a number exists by Lemma~\ref{lem:phi_larger_smaller_exist} since the functor $\Phi_{k-1, k}$ is slope-compatible. We may also harmlessly increase $\lambda_{k, +}$ to be larger than $\lambda_k$ if necessary. Then select the objects~$Q_{k, 0}, Q_{k, 1} \in \cA_{k}$ as in the second part of Definition~\ref{def:uniform_presentation_property} applied to the category~$\cA_{k}$ with slope threshold~$\lambda_k$ such that their minimal HN-slopes are larger than~$\lambda_{k, +}$.

  The end result of the selection process can be roughly illustrated with the following diagram:
  \begin{center}
  \begin{tikzpicture}[
      x=0.5cm,
      y=1cm,
      interval/.style={line width=3pt},
      endpoint/.style={line width=1pt},
      every node/.style={font=\small}
  ]

  \draw[line width=0.6pt] (-1,0) -- (30,0);

  \foreach \a/\b in {
      0/3,
      4/6,
      7/10,
      18/21,
      22/25,
      26/29
  }{
      \draw[interval] (\a,0) -- (\b,0);
      \draw[endpoint] (\a,-0.13) -- (\a,0.13);
      \draw[endpoint] (\b,-0.13) -- (\b,0.13);
  }

  \foreach \p in {12,14,16}{
      \fill (\p,0) circle[radius=2.5pt];
  }

  \node[above=5pt] at (1.5,0) {$\mu_{\mathrm{HN}}(P_{1,\bullet})$};
  \node[above=5pt] at (5,0)   {$\cdots$};
  \node[above=5pt] at (8.5,0) {$\mu_{\mathrm{HN}}(P_{n,\bullet})$};

  \node[above=5pt] at (12,0) {$\lambda_n$};
  \node[above=5pt] at (14,0) {$\cdots$};
  \node[above=5pt] at (16,0) {$\lambda_1$};

  \node[above=5pt] at (19.5,0) {$\mu_{\mathrm{HN}}(Q_{1,\bullet})$};
  \node[above=5pt] at (23.5,0) {$\cdots$};
  \node[above=5pt] at (27.5,0) {$\mu_{\mathrm{HN}}(Q_{n,\bullet})$};

  \end{tikzpicture}
  \end{center}
  where the $\mu_{\mathrm{HN}}(-)$ labels mean that all slopes from the Harder--Narasimhan filtration of the corresponding objects fit inside of the segment, and all points are ``sufficiently far'' from each other. Technically speaking, the process does not guarantee the linear order of rational numbers shown on the line above; the numbers correspond to slopes in different categories and should not be directly compared, the proper sense in which one point is ``to the left'' or ``to the right'' of the adjacent point depends on the gluing functors $\Phi_{i, i+1}$ and is precisely specified in the construction above.

  Now that we have chosen all resolving objects, we can proceed to the actual proof. Let~$F \in T$ be an arbitrary object. The semi-orthogonal decomposition of~$T$ produces a tower
  \[ 0 = F_{n} \to F_{n-1} \to \ldots \to F_1 \to F_0 = F, \]
  such that for any~$i = 1, \ldots, n$ the cone~$E_i := \Cone(F_{i} \to F_{i-1})$ lies in the component~$D^{b}(\cA_{i}) \subset T$. Denote by~$L_{i}(-)$ and~$R_{i}(-)$ the operations on the derived category~$D^{b}(\cA_{i})$ as in Remark~\ref{rem:orlov_component_triangle} corresponding to the selected objects
  \[ P_{1, \bullet}, \ldots,  P_{n, \bullet}, Q_{1, \bullet}, \ldots, Q_{n, \bullet}. \]
  Then for each~$i = 1, \ldots, n$ by Lemma~\ref{lem:orlov_argument_for_curvelike_categories} we have a distinguished triangle
    \begin{equation}
      \label{eq:orlov_triangles_separate}
      L_{i}(E_i) \to E_i \oplus E_{i}^\prime \to R_{i}(E_i) \to L_{i}(E_i)[1]
    \end{equation}
  in the category~$D^{b}(\cA_{i})$. Define the object
  \[ \widetilde{F} := F \oplus \bigoplus_{i = 1}^{n} E_i^\prime, \]
  where we implicitly use the embedding functors of the components~$D^{b}(\cA_{i}) \monoarrow T$.
  The semi-orthogonal decomposition of~$T$ induces a tower for the object~$\widetilde{F}$:
  \[ 0 = \widetilde{F}_{n} \to \widetilde{F}_{n-1} \to \ldots \to \widetilde{F}_1 \to \widetilde{F}_0 = \widetilde{F}, \]
  where now the cones~$\Cone(\widetilde{F}_i \to \widetilde{F}_{i-1})$ are isomorphic to the direct sums~$E_i \oplus E_{i}^\prime$. The triangles~(\ref{eq:orlov_triangles_separate}) can now be used to refine the tower for~$\widetilde{F}$:
    \begin{equation}
      \label{eq:refined_tower}
      0 = \widetilde{F}_{n} \to \widetilde{F}_{n, L} \to \widetilde{F}_{n-1} \to \widetilde{F}_{n-1, L} \to \ldots \to \widetilde{F}_{2, L} \to \widetilde{F}_{1} \to \widetilde{F}_{1, L} \to \widetilde{F}_0 = \widetilde{F},
    \end{equation}
  where for each~$i = 1, \ldots, n$ we have the isomorphisms
  \[ \Cone(\widetilde{F}_{i} \to \widetilde{F}_{i, L}) \iso L_{i}(E_i), \quad \Cone(\widetilde{F}_{i, L} \to \widetilde{F}_{i-1}) \iso R_{i}(E_i). \]

  We claim that the tower (\ref{eq:refined_tower}) is split in the sense of Definition~\ref{def:tower_split} at each $\widetilde{F}_{i}$ for $i = 1, \ldots, n-1$; in other words, we claim that the cone of the composition
  \[ \widetilde{F}_{i+1, L} \to \widetilde{F}_{i} \to \widetilde{F}_{i, L} \]
  is isomorphic to the direct sum $R_{i+1}(E_{i+1}) \oplus L_{i}(E_i)$ of cones of the two composed morphisms. For this, we need to prove that the gluing morphism, given by the composition of morphisms in $T$,
    \begin{equation}
      \label{eq:main_gluing_morphism}
      L_{i}(E_{i}) \to E_{i} \oplus E^{\prime}_{i} \to E_{i+1} [1] \oplus E_{i+1}^\prime [1] \to R_{i+1}(E_{i+1}) [1],
    \end{equation}
  vanishes. Note that by the definition of the object $\widetilde{F}$ the middle map factors via the map of direct summands
  \[ E_{i} \oplus E^{\prime}_{i} \xrightarrow{(\id, 0)} E_{i} \to E_{i+1}[1] \xrightarrow{(\id, 0)^{T}} E_{i+1} [1] \oplus E_{i+1}^\prime [1]. \]
  By the definition of the gluing functor $\Phi := \Phi_{i, i+1}$ the vanishing of the morphism (\ref{eq:main_gluing_morphism}) in $T$ is equivalent to the vanishing of the composition
    \begin{equation}
      \label{eq:main_gluing_morphism_transferred}
      L_{i}(E_{i}) \to E_{i} \oplus E^{\prime}_{i} \to E_{i} \to \Phi(E_{i+1} [1]) \to \Phi(E_{i+1} [1] \oplus E_{i+1}^\prime [1]) \to \Phi(R_{i+1}(E_{i+1}) [1]),
    \end{equation}
  of maps in the category $D^{b}(\cA_{i})$.

  Now we just observe that our choices of the numbers
  \[ \lambda_{i}, \lambda_{i+1}, \mu_{i, \pm}(P_{i, \bullet}), \mu_{i, \pm}(Q_{i, \bullet}), \mu_{i+1, \pm}(P_{i+1, \bullet}), \mu_{i+1, \pm}(Q_{i+1, \bullet}) \]
  imply that the numerical conditions from Lemma~\ref{lem:key_lemma} are satisfied for the functor $\Phi$, and the map proved to be zero in that lemma is exactly the gluing morphism~(\ref{eq:main_gluing_morphism_transferred}). Thus the map~(\ref{eq:main_gluing_morphism}) is zero, and the tower~(\ref{eq:refined_tower}) is split at each $\widetilde{F}_{i}$, as claimed.

  Now we are essentially done. We have proved that skipping almost half of the ``levels'' of the tower~(\ref{eq:refined_tower}) results in the tower
  \[ 0 = \widetilde{F}_n \to \widetilde{F}_{n, L} \to \widetilde{F}_{n-1, L} \to \ldots \to \widetilde{F}_{2, L} \to \widetilde{F}_{1, L} \to \widetilde{F}_0 = \widetilde{F} \]
  with $n$ intermediate levels such that the consecutive cones are direct sums
  \[ R_{i+1}(E_{i+1}) \oplus L_{i}(E_i) \in \add(P_{i+1, 0} \oplus Q_{i+1, 0} \oplus P_{i, 1} \oplus Q_{i, 1}). \]
  As such, the object $\widetilde{F}$ can be constructed from the object
  \[ \bigoplus_{i = 1}^{n} P_{i, 0} \oplus P_{i, 1} \oplus Q_{i, 0} \oplus Q_{i, 1} \in T \]
  using at most $n$ cones. The arbitrary object $F$ we started with is a direct summand of $\widetilde{F}$. Thus the Rouquier dimension of $T$ is at most $n$, as we wanted to show.
\end{proof}

\begin{remark}
  Note that the proof relies on both limit conditions from Definition~\ref{def:slope_compatible_functor}: we use the first during the selection of the objects $Q_{i, \bullet}$ and the second during the selection of the constants $\lambda_i$.
\end{remark}

The most natural example of a triangulated category $T$ with a semi-orthogonal decomposition satisfying the assumptions of Theorem~\ref{thm:main_theorem} is given by the projectivization of a vector bundle over a curve. In this case all components of the semi-orthogonal decomposition are equivalent to $\Dbcoh(C)$ for a single curve $C$, but, as the proof of Theorem~\ref{thm:main_theorem} shows, we still need to choose different sets of constants for each copy of $\Dbcoh(C)$.

\begin{corollary}[{see Corollary~\ref{cor:projectivizations_satisfy_orlov}}]
  \label{impl:projectivizations_satisfy_orlov}
  Let $C$ be a smooth projective curve, let $E$ be a vector bundle on $C$, and let $\pi\colon \PP_{C}(E) \to C$ be the relative projectivization morphism. Then $\PP_{C}(E)$ satisfies Orlov's conjecture, i.e., $\rdim \Dbcoh(\PP_{C}(E)) = \dim \PP_{C}(E)$.
\end{corollary}

\begin{proof}
  By Orlov's theorem on projectivizations \cite{orlov-blowups} there exists a semi-orthogonal decomposition
  \[ D(\PP_{C}(E)) = \langle D(C), D(C) \otimes \OO(H), \ldots, D(C) \otimes \OO((\rk E - 1) \cdot H) \rangle. \]
  By the projection formula we have
  \[ \RHom_{D(\PP_{C}(E))}(\pi^* M, \pi^*M^\prime \otimes \OO(H)) \caniso \RHom_{D(C)}(M, M^\prime \otimes E^\dual), \]
  so each adjacent gluing functor from the statement of Theorem~\ref{thm:main_theorem} is isomorphic to the tensor multiplication by the vector bundle $E^\dual$. Clearly this multiplication is a slope-compatible functor: it decreases $\mu_{-}$ of any coherent sheaf by $-\mu_{-}(E^\dual)$ and increases $\mu_{+}$ by $\mu_{+}(E^\dual)$. Thus by Theorem~\ref{thm:main_theorem} we have $\rdim \PP_{C}(E) \leq \rk(E) = \dim \PP_{C}(E)$. By the standard geometric lower bound on Rouquier dimension (Lemma~\ref{lem:rouquier_geometric_bounds}) this implies the equality.
\end{proof}

The following variant of the main theorem also holds: the semi-orthogonal decomposition in the statement could be not just a linear sequence of $n$ curve-like categories, but a linear sequence of $n$ blocks of pairwise orthogonal curve-like categories. The proof is the same, just with more indices everywhere. The constants in each fully orthogonal block could be chosen independently of each other. We state the result below, but leave the proof to the reader.

\begin{proposition}
  \label{prop:blockified_main_theorem}
  Let~$T$ be a triangulated category which admits a semi-orthogonal decomposition
  \[ T = \langle T_1, T_2, \ldots, T_n \rangle \]
  such that each~$T_i$ is an orthogonal sum~$\oplus_{j = 1}^{m_i} D^{b}(\cA_{i, j})$, where~$m_i \in \ZZ_{\geq 1}$ is the number of components and each~$\cA_{i, j}$ admits a slope function~$\mu_{i, j}$ so that the pair~$(\cA_{i, j}, \mu_{i, j})$ is a curve-like abelian category. Assume that for any two pairs~$(i, j), (i + 1, j^\prime)$ such that~$j \leq m_i$ and~$j^\prime \leq m_{i+1}$ the gluing functor
  \[ D^{b}(\cA_{i+1, j^\prime}) \to D^{b}(\cA_{i, j}) \]
  is the derived functor of some slope-compatible functor~$(\cA_{i+1, j^\prime}, \mu_{i+1, j^\prime}) \to (\cA_{i, j}, \mu_{i, j})$. Then the Rouquier dimension of~$T$ is at most~$n$.
\end{proposition}

This version produces more examples of varieties satisfying Orlov's conjecture. We explicitly mention a prominent example.

\begin{corollary}[{see Corollary~\ref{cor:relative_grassmannians}}]
  \label{impl:relative_grassmannians}
  Let~$C$ be a smooth projective curve, and let~$E$ be a vector bundle on~$C$. Let~$0 < k < \rk(E)$ be an integer. Consider the relative Grassmannian~$\pi\colon \Gr_{C}(k, E) \to C$. Then $\Gr_{C}(k, E)$ satisfies Orlov's conjecture, i.e., the Rouquier dimension of~$\Dbcoh(\Gr_{C}(k, E))$ equals~$\dim \Gr_{C}(k, E)$.
\end{corollary}

\begin{proof}
  This is a direct analogue of Corollary~\ref{cor:projectivizations_satisfy_orlov} using a relative version of Kapranov's full exceptional collection on Grassmannians~\cite{kapranov-homogeneous}, which can be divided into blocks of pairwise orthogonal objects.
\end{proof}

\section{Orbifold surfaces and blow-ups of ruled surfaces}
\label{sec:orbifold_mckay}

In this section we show that a straightforward application of Theorem~\ref{thm:main_theorem} to some stacky surfaces implies Orlov's conjecture for some non-trivial blow-ups of ruled surfaces. As noted in the introduction, this implies, in particular, that any rational surface has Rouquier dimension two.

First, observe that the notion of the relative projectivization of a vector bundle works perfectly fine in the context of stacks. If~$\mathcal{X}$ is a tame, smooth and projective orbifold curve (Definition~\ref{def:orbifold_curve}) and~$\mathcal{V}$ is a vector bundle on~$\mathcal{X}$, we can define the projectivization~$\pi\colon \PP_{\mathcal{X}}(\mathcal{V}) \to \mathcal{X}$ via an étale atlas of~$\mathcal{X}$.  The resulting object~$\PP_{\mathcal{X}}(\mathcal{V})$ is a smooth Deligne--Mumford stack of dimension~$\rk(\mathcal{V})$.

\begin{lemma}
  \label{impl:orbifold_projectivizations_satisfy_orlov}
  Let $\mathcal{X}$ be a tame, smooth and projective orbifold curve, and let $\mathcal{V}$ be a vector bundle on it. Then $\rdim(\PP_{\mathcal{X}}(\mathcal{V})) = \rk(\mathcal{V})$.
\end{lemma}

\begin{proof}
  We follow the same argument as in  Corollary~\ref{impl:projectivizations_satisfy_orlov}. A combination of Orlov's semi-orthogonal decomposition for projectivizations with a base change result shows there exists a semi-orthogonal decomposition~\cite[Cor.~6.8]{bergh-schnurer}:
  \[ \Dbcoh(\PP_{\mathcal{X}}(\mathcal{V})) = \langle \Dbcoh(\mathcal{X}), \Dbcoh(\mathcal{X}) \otimes \OO(1), \ldots, \Dbcoh(\mathcal{X}) \otimes \OO(\rk \mathcal{V} - 1) \rangle, \]
  where all adjacent gluing functors are tensor multiplications by the vector bundle $\mathcal{V}^\dual$ on the category $\Dbcoh(\mathcal{X})$. Those functors are slope-compatible, so Theorem~\ref{thm:main_theorem} applies.
\end{proof}

Naturally, similar arguments apply to relative Grassmannians. We state the result without proof.

\begin{lemma}
  \label{impl:orbifold_grassmannians_satisfy_orlov}
  Let~$\mathcal{X}$ be a tame, smooth and projective orbifold curve, and let~$\mathcal{V}$ be a vector bundle on~$\mathcal{X}$. Let~$0 < k < \rk(\mathcal{V})$ be an integer. Consider the relative Grassmannian~$\pi\colon \Gr_{\mathcal{X}}(k, \mathcal{V}) \to \mathcal{X}$. Then $\Gr_{\mathcal{X}}(k, \mathcal{V})$ satisfies Orlov's conjecture, i.e., the Rouquier dimension of~$\Dbcoh(\Gr_{\mathcal{X}}(k, \mathcal{V}))$ equals~$\dim \Gr_{\mathcal{X}}(k, \mathcal{V})$.
\end{lemma}

From now until the end of this section all vector bundles $\mathcal{V}$ we consider are assumed to have rank $2$. If the stack $\PP_{\mathcal{X}}(\mathcal{V})$ has only finitely many stacky points, then its coarse moduli space $Y$ is a projective surface, with at worst cyclic quotient singularities. This can easily be checked via a local model: étale-locally, near a point $x \in \mathcal{X}$ with stabilizer group isomorphic to $\ZZ / n \ZZ$, the stack $\PP_{\mathcal{X}}(\mathcal{V})$ can be described as the quotient of the product~$\A^1 \times \PP^1$ with the coordinates $(x, [ u : v ])$ by the action
  \begin{equation}
    \label{eq:orbifold_projectivization_local_model}
    (x, [u : v]) \mapsto ( \zeta x, [ \zeta^{a} u : \zeta^{b} v ]),
  \end{equation}
where $\zeta$ is a primitive $n$-th root of unity and $a, b$ are the weights of the $\ZZ / n \ZZ$ action on the fiber of the rank two vector bundle $\mathcal{V}$. If $\gcd(n, a - b)$ is not equal to $1$, the whole line $\{ 0 \} \times \PP^1$ has nontrivial stabilizers; otherwise, only two points $(0, [0:1])$ and $(0, [1:0])$ have nontrivial stabilizers. The coarse moduli space of the stacky quotient is the geometric quotient by the action of the finite group, so both singularities of the coarse moduli space of this local model are cyclic quotient singularities.

What does Lemma~\ref{impl:orbifold_projectivizations_satisfy_orlov} tell us about the triangulated categories associated to coarse moduli spaces of the stacks of the form $\PP_{\mathcal{X}}(\mathcal{V})$? Since the singularities are quotients by the cyclic group action, this relation happens to be a part of the derived McKay correspondence as studied in, for example,~\cite{ishii-ueda-mckay}.

\begin{proposition}[{\cite{ishii-ueda-mckay}}]
  \label{prop:mckay_implies_orlov_for_some_surfaces}
  Let~$\mathcal{X}$ be a tame, smooth and projective orbifold curve, and let~$\mathcal{V}$ be a rank two vector bundle on it. Assume that the projectivization~$\PP_{\mathcal{X}}(\mathcal{V})$ has only finitely many stacky points. Let~$Y$ be the coarse moduli space of~$\PP_{\mathcal{X}}(\mathcal{V})$, and let~$\widetilde{Y} \to Y$ be the minimal resolution of singularities. Then the smooth projective surface~$\widetilde{Y}$ satisfies Orlov's conjecture, i.e.,~$\rdim \widetilde{Y} = 2$.
\end{proposition}

\begin{proof}
  By Lemma~\ref{impl:orbifold_projectivizations_satisfy_orlov} the projectivization $\PP_{\mathcal{X}}(\mathcal{V})$ has Rouquier dimension two. Since we have a standard lower bound $\rdim \Dbcoh(\widetilde{Y}) \geq 2$ by the ghost lemma~\cite{rouquier-dimension}, to prove the equality it is enough to show that $\Dbcoh(\widetilde{Y})$ is an admissible subcategory in $\Dbcoh(\PP_{\mathcal{X}}(\mathcal{V}))$ since this provides an upper bound on Rouquier dimension. This is part of the main result~\cite[Thm.~1.4]{ishii-ueda-mckay} since the orbifold surface $\PP_{\mathcal{X}}(\mathcal{V})$ is exactly the canonical stack associated to the singular surface $Y$ with cyclic quotient singularities.
\end{proof}

\begin{remark}
  \label{rem:finiteness_of_stacky_points}
  Using the local model~(\ref{eq:orbifold_projectivization_local_model}), it is easy to check that the projectivization~$\PP_{\mathcal{X}}(\mathcal{V})$ has finitely many stacky points if and only if over each stacky point~$p \in \mathcal{X}$ the representation of the stabilizer group of~$p$ in the fiber~$\mathcal{V}_p \iso \CC^2$ splits into a direct sum of two characters $\chi_1$ and $\chi_2$ such that $\chi_1 \otimes \chi_2^\dual$ is a generator of the character group; in terms of the constants $a, b$ from the local model, this means that $\gcd(n, a-b) = 1$.
\end{remark}

This leads to the question: which surfaces can be obtained as minimal resolutions of singularities of coarse moduli spaces for orbifold surfaces of the form $\PP_{\mathcal{X}}(\mathcal{V})$? The answer to this question also happens to be well-known. To state it, first recall the relation between vector bundles on the orbifold curve $\mathcal{X}$ and on the underlying coarse moduli space $X$. The most basic part of the correspondence is the following observation.

\begin{lemma}
  \label{lem:quasiparabolic_data}
  Let $\mathcal{X}$ be a tame, smooth and projective orbifold curve, and let $\mathcal{V}$ be a vector bundle of rank two on $\mathcal{X}$. Let $m\colon \mathcal{X} \to X$ be the coarse moduli space morphism. Then the pushforward $E := m_* \mathcal{V}$ is a vector bundle of rank two on $X$. If the stack $\PP_{\mathcal{X}}(\mathcal{V})$ has only finitely many stacky points, then for any point $p \in X$ which has a nontrivial stabilizer group in $\mathcal{X}$ the fiber $E_p$ of the bundle $E$ has a canonical one-dimensional subspace $E_p^\prime \subset E_p$.
\end{lemma}

\begin{proof}
  The pushforward~$m_* \mathcal{V}$ is torsion-free, so it is necessarily a vector bundle. Since~$\mathcal{X}$ is tame, étale-locally near a point~$p \in X$ with the stabilizer group~$\ZZ / n \ZZ$ the vector bundle~$\mathcal{V}$ is given by a two-dimensional representation of~$\ZZ / n \ZZ$, with a generator acting as
  \[ (v_1, v_2) \mapsto (\zeta^{a} v_1, \zeta^{b} v_2), \]
  where~$\zeta$ is a primitive~$n$-th root of unity, $a$ and $b$ are integers between $0$ and $n-1$, and we may assume that~$a < b$ since they are distinct (Remark~\ref{rem:finiteness_of_stacky_points}). Local sections of~$E \caniso m_* \mathcal{V}$ are identified with invariant local sections of the vector bundle~$\mathcal{V}$, which are pairs of polynomials
  \[ (f, g) \in \CC[x]^{\oplus 2} \]
  such that~$f(\zeta x) = \zeta^{a} f(x)$ and~$g(\zeta x) = \zeta^{b} g(x)$. The invariant local section~$(0, x^b)$ vanishes at the origin up to order~$b$, and modulo~$x^n$ this is the only such section up to scaling, all the others have zeros of order~$a < b$. This special section canonically determines a one-dimensional subspace of the fiber of~$E$ at each stacky point.
\end{proof}

Let~$Y$ be the coarse moduli space of~$\PP_{\mathcal{X}}(\mathcal{V})$. Since the coarse moduli space morphism
\[
    m\colon \mathcal{X} \to X
\]
is an isomorphism away from finitely many points, there exists a natural birational map of surfaces~$Y \dashrightarrow \PP_{X}(m_* \mathcal{V})$. It turns out that when~$\PP_{\mathcal{X}}(\mathcal{V})$ has only finitely many stacky points, on the minimal resolution of singularities of~$Y$ the indeterminacy of the birational map becomes resolved, so we get a regular map to~$\PP_{X}(m_* \mathcal{V})$, and this map is an iterated blow-up of a particular nature. This particular class of iterated blow-ups admits an explicit description~\cite[Sec.~2.1]{rollin-singer-parabolic}. For convenience we introduce a name for this class of maps.

\begin{definition}
  \label{def:parabolic_iterated_blowup}
  Let~$X$ be a smooth projective curve, and let~$E$ be a vector bundle of rank~$2$, and let~$\PP_{X}(E)$ be the relative projectivization. We say that a birational morphism~$S \to \PP_{X}(E)$ is a \textit{parabolic iterated blow-up} of~$\PP_{X}(E)$ if there exists a finite set of closed points~$X_s \subset X$ and their lifts $\iota\colon X_s \monoarrow \PP_{X}(E)$ along $\pi\colon \PP_{X}(E) \to X$ such that $S$ can be obtained via the following procedure:
  \begin{itemize}
  \item First, blow up the chosen set of lifts $X_s \subset \PP_{X}(E)$. Second, over each point~$p \in X_s$ blow up the unique singular point of the fiber over~$p$. Denote the resulting surface by~$P$. For any choices of $X_s \subset X$ and the lifts $X_s \monoarrow \PP_{X}(E)$ the morphism~$P \to \PP_{X}(E)$ is declared to be the simplest parabolic iterated blow-up.
  \item We introduce a temporary definition: an iterated blow-up~$S \to \PP_{X}(E)$ is called \textit{special} (with respect to $X_s \subset X$) if for any point~$p \in X_s$ the fiber of the map~$S \to X$ over~$p$ is a linear chain of rational curves with negative self-intersections such that exactly one component is a~$(-1)$-curve, and this component is not at the ends of the chain. We say a point~$s \in S$ is \textit{special} if it lies in the fiber over one of the points~$p \in X_s$ and it is one of the two intersection points of the unique~$(-1)$-curve in the fiber with other irreducible components. It is easy to check that a blow-up of a special point in a special iterated blow-up results in a special iterated blow-up.
  \item Observe that the map~$P \to \PP_{X}(E)$ is special in the sense above. The set of \textit{parabolic iterated blow-ups} $S \to \PP_{X}(E)$ is the smallest set of special iterated blow-ups that contains the map $P \to \PP_{X}(E)$ and is closed under blow-ups of special points.
  \end{itemize}
\end{definition}

Note that Lemma~\ref{lem:quasiparabolic_data} does not provide an equivalence of categories. In fact, to the subspace~$E_p^\prime \subset E_p$ we can also attach a rational \textit{weight} describing the action of the stabilizer group of the point~$p \in \mathcal{X}$ on the fiber~$\mathcal{V}_p \iso \CC^2$. That extra constant captures more information about~$\mathcal{X}$ and~$\mathcal{V}$~\cite{borne-parabolic-bundles-and-orbifolds}. However, the same information also determines a specific sequence of blow-ups of the surface~$\PP_{X}(E)$: it starts by blowing up the points corresponding to subspaces~$E_p^\prime \subset E_p$, and proceeds by a sequence of further blow-ups determined by the weight.

\begin{proposition}[{\cite[Thm.~3.3.1]{rollin-singer-parabolic}}]
  \label{prop:characterization_of_minimal_resolutions}
  Let $X$ be a smooth projective curve, and let $E$ be a vector bundle of rank $2$, and denote by $\PP_{X}(E)$ the relative projectivization. Then for a smooth projective surface $\widetilde{Y}$ the following are equivalent:
  \begin{enumerate}
  \item There exists a morphism $\widetilde{Y} \to \PP_{X}(E)$ which is a parabolic iterated blow-up in the sense of Definition~\ref{def:parabolic_iterated_blowup}.
  \item There exists a smooth projective orbifold curve $\mathcal{X}$ with coarse moduli space morphism $m\colon \mathcal{X} \to X$ and a rank two vector bundle $\mathcal{V}$ on it such that $m_* \mathcal{V} \iso E$, the projectivization $\mathcal{Y} := \PP_{\mathcal{X}}(\mathcal{V})$ has finitely many stacky points, and $\widetilde{Y}$ is a minimal resolution of singularities of the coarse moduli space $\mathcal{Y} \to Y$.
  \end{enumerate}
\end{proposition}

\begin{proof}
  This is proved in \cite[Thm.~3.3.1]{rollin-singer-parabolic}, with the blow-up procedure from Definition~\ref{def:parabolic_iterated_blowup} agreeing with the one in \cite[Sec.~2.1]{rollin-singer-parabolic}. Technically speaking, Rollin and Singer consider only \textit{hyperbolic} orbifold curves, i.e., the ones with negative Euler characteristic, but, as they note themselves in~\cite[Thm.~3.3.1]{rollin-singer-parabolic}, the statement and the proof concern local neighborhoods of each stacky point separately, so the global hyperbolicity assumption is irrelevant.
\end{proof}

A combination of the results above proves Theorem~\ref{thm:blowups_satisfy_orlov}. We restate the theorem.

\begin{theorem}[{see Theorem~\ref{thm:blowups_satisfy_orlov}}]
  \label{impl:blowups_satisfy_orlov}
  Let $X$ be a smooth projective curve, and let $E$ be a rank two vector bundle on $X$. Consider the projectivization morphism $\pi\colon \PP_{X}(E) \to X$. Let $X_s \subset X$ be a finite set of closed points, and let $\iota\colon X_s \monoarrow \PP_{X}(E)$ be the set of lifts of $X_s$ along the morphism $\pi\colon \PP_{X}(E) \to X$. Then the blow-up $S$ of $\PP_{X}(E)$ in the set $\iota(X_s) \subset \PP_{X}(E)$ satisfies Orlov's conjecture, i.e., $\rdim \Dbcoh(S) = 2$. Moreover, if $S^\prime \to S$ is a birational morphism whose composite $S^\prime \to S \to \PP_{X}(E)$ is a parabolic iterated blow-up of $\PP_{X}(E)$ (Definition~\ref{def:parabolic_iterated_blowup}) with respect to $(X_s, \iota)$, then $S^\prime$ also satisfies Orlov's conjecture.
\end{theorem}

\begin{proof}
  Since $S$ and $S^\prime$ are smooth projective surfaces, we know that $\rdim \Dbcoh(S) \geq 2$ and $\rdim \Dbcoh(S^\prime) \geq 2$ by the standard Rouquier's ghost lemma argument, so it is enough to establish the upper bound.

  The surface~$S$ is not by itself a parabolic iterated blow-up in the sense of Definition~\ref{def:parabolic_iterated_blowup}, but blowing up the singular points of the fibers of~$S \to X$ over~$X_s \subset X$ by definition results in the basic parabolic iterated blow-up called~$P \to \PP_{X}(E)$ in Definition~\ref{def:parabolic_iterated_blowup}. The pullback functor along the map~$P \to S$ is an embedding~$\Dbcoh(S) \monoarrow \Dbcoh(P)$ of an admissible subcategory. Thus~$\rdim S \leq \rdim P$. So it is enough to prove that for any parabolic iterated blow-up~$S^\prime \to \PP_{X}(E)$ we have~$\rdim \Dbcoh(S^\prime) \leq 2$.

  By Proposition~\ref{prop:characterization_of_minimal_resolutions} the surface~$S^\prime$ is a minimal resolution of singularities for the coarse moduli space of the stacky surface~$\PP_{\mathcal{X}}(\mathcal{V})$, where~$\mathcal{X}$ is a smooth projective orbifold curve and~$\mathcal{V}$ is a rank two vector bundle on~$\mathcal{X}$ such that~$\PP_{\mathcal{X}}(\mathcal{V})$ has finitely many stacky points. Then Proposition~\ref{prop:mckay_implies_orlov_for_some_surfaces} applies and finishes the proof.
\end{proof}

The basic case of Theorem~\ref{thm:blowups_satisfy_orlov} can be applied to a very natural class of surfaces.

\begin{corollary}[{see Corollary~\ref{cor:plane_blowups_satisfy_orlov}}]
  \label{impl:plane_blowups_satisfy_orlov}
  Let $S$ be a smooth projective rational surface. Then~$S$ satisfies Orlov's conjecture, i.e., $\rdim \Dbcoh(S) = 2$.
\end{corollary}

\begin{proof}
  First consider the special case where $S$ is a blow-up of finitely many distinct points in the projective plane $\PP^2$. Let~$Z \subset \PP^2$ be the set of blown-up points. Pick a point~$y \in \PP^2$ in the complement to the (finitely many) lines passing through two or more of the points from~$Z$, and let~$f\colon Y \to \PP^2$ be the blow-up of~$\PP^2$ in the point~$y$. Then the linear projection from~$y$ defines a morphism~$\pi\colon Y \to \PP^1$ which is a projectivization of a rank two vector bundle. Moreover, by construction the points $f^{-1}(Z) \subset Y$ lie in distinct fibers of the map~$\pi\colon Y \to \PP^1$. Thus by Theorem~\ref{thm:blowups_satisfy_orlov} the blow-up~$\widetilde{Y}$ of~$Y$ in the set~$f^{-1}(Z)$ has Rouquier dimension two. However, the surface~$\widetilde{Y}$ is the blow-up of~$\PP^2$ in the finite set~$Z \cup \{ y \}$. By contracting the exceptional divisor over~$y$ we obtain a morphism~$\widetilde{Y} \to S$ which is a blow-up of a single point. Then~$\Dbcoh(S)$ is an admissible subcategory of~$\Dbcoh(\widetilde{Y})$. In particular,~$\rdim \Dbcoh(S) \leq \rdim \Dbcoh(\widetilde{Y}) = 2$. Thus $\rdim S = 2$ by the standard lower bound from Lemma~\ref{lem:rouquier_geometric_bounds}.

  Since blowing up cannot decrease Rouquier dimension, to reduce the case of an arbitrary rational surface to the special case above, it is enough to show that any rational surface $Y$ admits a sequence of blow-ups $\widetilde{Y} \to Y$ such that $\widetilde{Y}$ is isomorphic to a blow-up of finitely many distinct points on $\PP^2$. This is well-known; we recall the proof in Lemma~\ref{lem:distinct_blowups_lemma} below.
\end{proof}

The lemma below is a classical fact about birational geometry of surfaces. It has been known to experts since~1916~\cite[Sec.~8]{alexander-cremona}. Surprisingly, we did not manage to find a reference where this fact is available as a separate citable statement, so we provide a full proof for the reader's convenience.

\begin{lemma}
  \label{lem:distinct_blowups_lemma}
  Let $S$ be a smooth projective rational surface. There exists a sequence of blow-ups $\widetilde{S} \to S$ such that $\widetilde{S}$ is isomorphic to a blow-up of finitely many distinct points in the plane $\PP^2$.
\end{lemma}

\begin{proof}
  By resolving the indeterminacy of the birational map $S \dashrightarrow \PP^2$ we may assume that $S$ is an iterated blow-up of $\PP^2$. Below we start with an arbitrary birational morphism $S \to \PP^2$ and gradually replace it by a different map from a further blow-up of $S$ to $\PP^2$ in a way that makes it closer and closer to being a blow-up of several distinct points in $\PP^2$.

  For any birational morphism~$f\colon Y \to X$ of surfaces denote by~$\delta(f)$ the sum, over all connected components of the exceptional divisor of~$f$, of the number of irreducible components in that connected component minus one. In particular,~$\delta(f)$ is zero if and only if the map~$f$ is a blow-up of several distinct points on~$X$. We will prove that if~$S$ is a surface admitting a birational morphism~$f\colon S \to \PP^2$ with~$\delta(f) > 0$, then there exists a blow-up~$\widetilde{S} \to S$ and a birational morphism~$\widetilde{f}\colon \widetilde{S} \to \PP^2$ such that~$\delta(\widetilde{f}) < \delta(f)$. By induction this would complete the proof of the lemma.

  Let~$f\colon S \to \PP^2$ be a birational morphism with~$\delta(f) > 0$. Let~$p, q_1, \ldots, q_n \in \PP^2$ be the set of exceptional values of~$f$, i.e., points whose preimages are curves. Without loss of generality we may assume that~$f^{-1}(p) \subset S$ has more than one irreducible component. Since~$f$ is a sequence of point blow-ups, it factors through the ``first'' blow-up of~$\PP^2$, with center in~$p$:
  \[ S \xrightarrow{g} \Bl(\PP^2, p) \to \PP^2. \]
  Note that~$\delta(g)$ is by construction strictly smaller than~$\delta(f)$. Let~$E \subset \Bl(\PP^2, p)$ be the exceptional divisor. The map~$g\colon S \to \Bl(\PP^2, p)$ has finitely many points~$l_1, \ldots, l_m \in E$ over which the fibers are curves. They correspond to lines through the point~$p$ in~$\PP^2$ that we will denote by the same symbols~$l_1, \ldots, l_m$. Pick any point~$p^\prime \in \PP^2$ which does not lie on any of the lines~$l_1, \ldots, l_m \subset \PP^2$ and such that the line $l \subset \PP^2$ spanned by $p$ and $p^\prime$ does not contain any of the points $q_1, \ldots, q_n$. Let~$S^\prime$ be the blow-up of the proper preimage of~$p^\prime$ in~$S$:
  \[ S^\prime \to \Bl(\PP^2, \{p, p^\prime\}) \to \Bl(\PP^2, p^\prime). \]
  By the choice of~$p^\prime$ the strict transform of the line~$l \subset \PP^2$ in~$S^\prime$ is a smooth~$(-1)$-curve which does not intersect any exceptional divisors of the map~$S^\prime \to \Bl(\PP^2, \{p, p^\prime\})$. Consider the contraction of the line~$l$ in $\Bl(\PP^2, \{p, p^\prime\})$:
  \[ \begin{aligned}
    S^\prime && \to \Bl(\PP^2, \{p, p^\prime\}) \to \PP^1 \times \PP^1
  \end{aligned} \]
  By construction the exceptional divisor of the composed map~$f^\prime\colon S^\prime \to \PP^1 \times \PP^1$ is a union of the exceptional divisor of~$g\colon S \to \Bl(\PP^2, p)$ with a single disjoint~$(-1)$ curve. In particular,~$\delta(f^\prime)$ is strictly smaller than~$\delta(f)$. Since the map~$f^\prime$ is an isomorphism over the complement of finitely many points of~$\PP^1 \times \PP^1$, we can choose a point~$r \in \PP^1 \times \PP^1$ such that the map~$f^\prime$ is an isomorphism over both~$\PP^1$'s passing through~$r$ in~$\PP^1 \times \PP^1$. Let~$\widetilde{S} \to S^\prime$ be the blow-up of the proper preimage of the point~$r$, and consider the composition
  \[ \widetilde{f}\colon \widetilde{S} \to \Bl(\PP^1 \times \PP^1, r) \to \PP^2, \]
  where the second map is a contraction of the proper transform of the two lines through the point~$r$. By construction the exceptional divisor of the map~$\widetilde{f}\colon \widetilde{S} \to \PP^2$ is a union of the exceptional divisor of the map~$g$ and three disjoint~$(-1)$-curves, so we have~$\delta(\widetilde{f}) = \delta(g) < \delta(f)$, as claimed.
\end{proof}

\section{Geometric exact functors are slope-compatible}
\label{sec:exact_are_slope_compatible}

The notion of a slope-compatible functor between curve-like abelian categories introduced in Definition~\ref{def:slope_compatible_functor} happens to be redundant in geometric situations: when both curve-like categories are the categories of coherent sheaves on smooth projective curves, any exact functor between them satisfies the remaining two conditions of a slope-compatible functor. We prove this in Proposition~\ref{prop:all_exact_are_slope_compatible} below. This section does not depend on any of the previously discussed results.

\begin{lemma}
  \label{lem:fm_formalism_for_exact_functors}
  Let $C$ and $C^\prime$ be smooth projective curves. Then there exists an equivalence of categories between
  \begin{itemize}
  \item the category of exact functors $\Coh(C) \to \Coh(C^\prime)$, and
  \item the category of coherent sheaves on the surface $C \times C^\prime$ which are pure of dimension one and whose support is finite over both $C$ and $C^\prime$.
  \end{itemize}
\end{lemma}

\begin{remark}
  Recall that we have a standing convention that all varieties, categories, and functors are $\CC$-linear. Some non-linear exact functors, such as taking the fiber at a generic point of the curve, are occasionally useful, but they are not covered by this lemma.
\end{remark}

\begin{proof}
  For any finite type separated schemes an exact functor $\Coh(C) \to \Coh(C^\prime)$ is a kernel transform with respect to a uniquely defined coherent sheaf $K \in \Coh(C \times C^\prime)$ which is flat over $C$ and whose support is finite over $C^\prime$~\cite[Tag~0FZN]{stacks-project}. When $C$ and $C^\prime$ are curves, $\supp(K)$ being finite over $C^\prime$ implies that $\dim \supp(K) \leq 1$. Since $K$ is flat over $C$, its support does not contain any subset of the form $\{c\} \times C^\prime$, and the flatness also implies that $K$ has no zero-dimensional torsion. Thus $K \in \Coh(C \times C^\prime)$ is a coherent sheaf of pure dimension one whose support is finite over both $C$ and $C^\prime$; any such sheaf is automatically flat over $C$.
\end{proof}

\begin{corollary}
  \label{cor:rank_action_of_exact_functors}
  Let $C$ and $C^\prime$ be smooth projective curves, and let $\Phi\colon \Coh(C) \to \Coh(C^\prime)$ be an exact functor. Then $\Phi$ sends torsion sheaves to torsion sheaves, and vector bundles to vector bundles. Moreover, there exists an integer $d \in \ZZ$ such that for any vector bundle $E \in \Coh(C)$ the rank of the vector bundle $\Phi(E)$ is equal to $d \cdot \rk(E)$.
\end{corollary}

\begin{proof}
  Clear from Lemma~\ref{lem:fm_formalism_for_exact_functors}.
\end{proof}

\begin{remark}
  Using Corollary~\ref{cor:rank_action_of_exact_functors} it is easy to see that if $E_1, E_2, \ldots \in \Coh(C)$ is a sequence of coherent sheaves with $\mu(E_i) \to +\infinity$, then the sequence $\mu(\Phi(E_i))$ also approaches positive infinity. The conditions on the maximal and minimal Harder--Narasimhan slopes required from a slope-compatible functor in Definition~\ref{def:slope_compatible_functor} require subtler arguments.
\end{remark}

\begin{lemma}
  \label{lem:adjoints_for_exact_functors}
  Let $C$ and $C^\prime$ be smooth projective curves, and let $\Phi\colon \Coh(C) \to \Coh(C^\prime)$ be an exact functor. Then there exist exact functors
  \[ \Phi^{L}, \Phi^{R}\colon \Coh(C^\prime) \to \Coh(C) \]
  which are the left and the right adjoint functors to $\Phi$, respectively.
\end{lemma}

\begin{proof}
  By Lemma~\ref{lem:fm_formalism_for_exact_functors} the functor $\Phi$ is a Fourier--Mukai transform with kernel $K \in \Coh(C \times C^\prime)$. The Fourier--Mukai kernels of adjoint (derived) functors are given by explicit formulas (see, e.g.,~\cite[Lem.~3.3]{kuznetsov-hochschild-homology}): for example, the kernel for the left adjoint functor is the derived dual object to $K$ tensored with $\omega_{C^\prime}[1]$. Since $K$ is a sheaf of pure dimension one on a smooth surface, by the Auslander--Buchsbaum formula its derived dual is also a coherent sheaf of pure dimension one, shifted to degree $1$. Thus the Fourier--Mukai kernel for the left adjoint functor is a coherent sheaf on $C \times C^\prime$ which is of pure dimension one and its support is equal to the support of $K$. Thus its exactness follows from Lemma~\ref{lem:fm_formalism_for_exact_functors}.
\end{proof}

Recall the notion of a bounded family of sheaves: a set of isomorphism classes of coherent sheaves $\{ \mathcal{F}_t \}_{t \in T} \subset \Coh(X)$ on a projective variety $X$ is called \textit{bounded} if there exists a finite type scheme $B$ and a flat family of sheaves $\widetilde{\mathcal{F}} \in \Coh(X \times B)$ on $X$ parametrized by $B$ such that for any $t \in T$ there exists a closed point $b \in B$ for which $\widetilde{\mathcal{F}}_{b} \iso \mathcal{F}_t$.

\begin{lemma}
  \label{lem:bounded_to_bounded}
  Let $X$ and $Y$ be projective varieties, and let $\Phi\colon \Coh(X) \to \Coh(Y)$ be a right exact functor. If $\{ \mathcal{F}_t \}_{t \in T} \subset \Coh(X)$ is a bounded family of coherent sheaves on $X$, then the image $\{ \Phi(\mathcal{F}_t) \}_{t \in T} \subset \Coh(Y)$ is a bounded family of coherent sheaves on $Y$.
\end{lemma}

\begin{proof}
  Since $X$ is a projective variety, a family $\{\mathcal{F}_t\}$ is bounded if and only if there exists a pair $P, Q \in \Coh(X)$ of coherent sheaves on $X$ such that each isomorphism class $\mathcal{F}_t$ is isomorphic to a cokernel of a morphism $P \to Q$ (see, e.g., \cite[Thm.~1.13]{kleiman-finitude}). Then, since the functor $\Phi$ is right exact, any sheaf from the family $\{ \Phi(\mathcal{F}_t) \}$ is isomorphic to a cokernel of some map $\Phi(P) \to \Phi(Q)$, and thus it is a bounded family.
\end{proof}

\begin{proposition}
  \label{prop:all_exact_are_slope_compatible}
  Let $C$ and $C^\prime$ be smooth projective curves, and let $\Phi\colon \Coh(C) \to \Coh(C^\prime)$ be an exact functor. Then $\Phi$ is a slope-compatible functor.
\end{proposition}

\begin{proof}
  We prove this by contradiction. If~$\Phi$ is exact but not slope-compatible, one of the two limit conditions from Definition~\ref{def:slope_compatible_functor} fails. The arguments are similar, so we will only handle one of the two conditions. Assume that there exists a sequence of coherent sheaves~$E_1, E_2, \ldots \in \Coh(C)$ satisfying~$\mu_{-}(E_i) \to +\infinity$ such that for their images the sequence~$\mu_{-}(\Phi(E_i))$ does not approach positive infinity.

  First we reduce the situation to the case where all~$E_i$'s are line bundles. Using Serre duality, it is easy to check that any coherent sheaf on a curve~$C$ satisfying~$\mu_{-} > 2 g(C) - 1$ is globally generated (and has no higher cohomology). This implies that for any~$N \gg 0$ a coherent sheaf on~$C$ satisfying the inequality~$\mu_{-} > N + 2 g(C) - 1$ is isomorphic to a quotient of~$(\mathcal{L}^{\otimes N})^{\oplus m}$, where~$\mathcal{L}$ is any line bundle of degree one on~$C$ and~$m$ is some multiplicity. Moreover, since the functor~$\Phi$ is right exact and the smallest slope function~$\mu_{-}$ does not decrease on quotient sheaves, the existence of a surjective morphism~$(\mathcal{L}^{\otimes N})^{\oplus m} \epiarrow E$ implies that~$\mu_{-}(\Phi(\mathcal{L}^{\otimes N})) \leq \mu_{-}(\Phi(E))$. Thus we can replace the sequence~$E_1, E_2, \ldots \in \Coh(C)$ by the sequence~$\mathcal{L}, \mathcal{L}^{\otimes 2}, \ldots \in \Coh(C)$ and preserve the condition that~$\mu_{-}(\Phi(\mathcal{L}^{\otimes i}))$ does not approach positive infinity.

  By definition this means that there exists some slope~$\lambda \in \QQ$ such that for infinitely many~$i \in \ZZ_{\geq 1}$ we have~$\mu_{-}(\Phi(E_i)) < \lambda$. By passing to a subsequence, we can assume that this inequality holds for every~$i \in \ZZ_{\geq 1}$. Now for any~$i \in \ZZ_{\geq 1}$ the coherent sheaf~$\Phi(E_i)$ admits a semi-stable quotient~$F_i$ of slope~$\mu(F_i) < \lambda$. Since each~$E_i$ is a line bundle, Corollary~\ref{cor:rank_action_of_exact_functors} implies that the rank of~$\Phi(E_i)$ does not depend on~$i$; in particular, the ranks of the quotient sheaves~$F_i$ are bounded above by a universal constant~$r$. Observe, moreover, that if~$\Phi(E_i) \to F_i$ is a nonzero morphism, then for any point~$p \in C^\prime$ the composition~$\Phi(E_i) \to F_i \xrightarrow{\cdot p} F_i (p)$ is also nonzero since~$F_i$ is a vector bundle. This lets us assume that the slope of~$F_i$ is between~$\lambda-1$ and~$\lambda$. We see that for any~$i \in \ZZ_{\geq 1}$ the coherent sheaf~$\Phi(E_i)$ admits a nonzero morphism into a semi-stable vector bundle~$F_i$ of rank at most~$r$ and with slope between~$\lambda-1$ and~$\lambda$. The main thing is that there are finitely many possible rank-degree pairs for such a vector bundle~$F_i$. For each rank-degree pair the set of semistable vector bundles is a bounded family~(see, e.g.,~\cite[Cor.~1.7.7]{huybrechts-lehn}), and a finite union of bounded families is, of course, bounded.

  To reach a contradiction, it remains to show that for any sequence~$E_1, E_2, \ldots \in \Coh(C)$ with~$\mu_{-}(E_i) \to +\infinity$ and any bounded family~$\{ \mathcal{F}_{t} \}_{t \in T}$ of isomorphism classes of vector bundles on~$C^\prime$ there exists some~$N \gg 0$ such that for any~$i > N$ and any sheaf~$\mathcal{F}_t \in \Coh(C^\prime)$ from the bounded family we have the vanishing
  \[ \Hom_{C^\prime}(\Phi(E_i), \mathcal{F}_{t}) = 0. \]
  To see this, use the right adjoint functor~$\Phi^{R}$, whose existence is guaranteed by Lemma~\ref{lem:adjoints_for_exact_functors}. For any~$i \in \ZZ_{\geq 1}$ and~$t \in T$ we have an isomorphism
  \[ \Hom_{C^\prime}(\Phi(E_i), \mathcal{F}_{t}) \caniso \Hom_{C}(E_i, \Phi^{R}(\mathcal{F}_t)). \]
  Since~$\Phi^{R}$ is an exact functor, by Lemma~\ref{lem:bounded_to_bounded} the set of coherent sheaves~$\{ \Phi^{R}(\mathcal{F}_t) \}$ is a bounded family. For any bounded family of vector bundles there exists a common upper bound on the maximal Harder--Narasimhan slope~$\mu_{+}$. So there exists~$\Lambda \in \QQ$ such that for any~$t \in T$ we have~$\mu_{+}(\Phi^{R}(\mathcal{F}_t)) < \Lambda$. But since by assumption~$\mu_{-}(E_i) \to +\infinity$, for all~$i$ starting from some~$N \gg 0$ we have
  \[ \mu_{-}(E_i) > \Lambda > \mu_{+}(\Phi^{R}(\mathcal{F}_t)), \]
  which implies the desired vanishing by the standard properties of semistable sheaves.
\end{proof}

\printbibliography
\end{document}